\pdfoutput=1 
\documentclass[11pt,reqno]{amsart}

\usepackage[T1]{fontenc}
\usepackage[utf8]{inputenc}
\usepackage[english]{babel}
\usepackage{amsmath,amssymb,amsthm}
\usepackage{array}
\usepackage{booktabs}
\usepackage{longtable}
\usepackage{needspace}
\usepackage{enumitem}
\usepackage{microtype}
\usepackage[a4paper,margin=3.1cm]{geometry}
\usepackage[colorlinks=true,linkcolor=black,citecolor=black,urlcolor=blue]{hyperref}
\usepackage{url}
\hypersetup{
  pdftitle={Twelve pairwise adjacent faces: a chirotope reduction and a computer-assisted proof of non-existence},
  pdfauthor={Andrei Pirozhkov},
  pdfsubject={Non-existence of a neighbourly polyhedral surface with twelve faces},
  pdfkeywords={neighbourly polyhedra, oriented matroids, chirotopes, polyhedral realizability, SAT, verified proof checking}
}
\theoremstyle{plain}
\newtheorem{theorem}{Theorem}[section]
\newtheorem{lemma}[theorem]{Lemma}
\newtheorem{proposition}[theorem]{Proposition}
\newtheorem{corollary}[theorem]{Corollary}
\theoremstyle{definition}
\newtheorem{definition}[theorem]{Definition}
\newtheorem{hypothesis}[theorem]{Hypothesis}
\newtheorem{remark}[theorem]{Remark}
\newtheorem{convention}[theorem]{Convention}
\theoremstyle{plain}
\newtheorem{maintheorem}{Theorem}

\newtheorem{mainproposition}[maintheorem]{Proposition}
\newcommand{\thmA}{\hyperlink{thmA}{Theorem~A}}
\newcommand{\propB}{\hyperlink{propB}{Proposition~B}}

\newcommand{\RR}{\mathbb{R}}
\newcommand{\FF}{\mathbb{F}_2}
\newcommand{\bra}[1]{[#1]}

\newcommand{\Ends}{\operatorname{Ends}}
\newcommand{\Aut}{\operatorname{Aut}}
\newcommand{\link}{\operatorname{lk}}

\newcommand{\OnB}{\mathrm{OnB}}
\newcommand{\Ord}{\mathrm{Ord}}
\newcommand{\refl}{\mathrm{refl}}
\newcommand{\xor}{\oplus}
\DeclareMathOperator{\dett}{det}

\begin{document}

\title[Twelve pairwise adjacent faces]{Twelve pairwise adjacent faces:\\ a chirotope reduction and\\ a computer-assisted proof of non-existence}

\author{Andrei Pirozhkov}
\thanks{Email: \href{mailto:pirozhkov.andrey.u@gmail.com}{\texttt{pirozhkov.andrey.u@gmail.com}}.
  ORCID: \href{https://orcid.org/0009-0008-6901-7843}{0009-0008-6901-7843}.}
\date{14 December 2026}

\subjclass[2020]{Primary 52B70; Secondary 52C40, 05C10, 68V15}
\keywords{neighbourly polyhedra, oriented matroids, chirotopes, polyhedral realizability, SAT, verified proof checking}

\begin{abstract}
We give a computer-assisted proof that no closed embedded polyhedral
surface in $\RR^3$ consists of twelve simple planar polygonal disks whose
supporting planes are pairwise distinct and whose pairwise intersections
are single common edges. Such a surface would have genus $6$ and realize
one of $59$ combinatorial maps.

We show that any realization can be perturbed into general position.
The signs of the $4\times4$ determinants formed from the twelve face
covectors and the covector of the plane at infinity then define a uniform
rank-$4$ chirotope. We use these signs to encode necessary conditions
on face boundaries, crossing parities and vertex geometry, obtaining
one Boolean formula per map.

We refuted all $59$ formulas by splitting them into $1\,385\,631$ leaf
cases. For each leaf, the computation recorded the acceptance of an LRAT
refutation by the formally verified checker \texttt{cake\_lpr}. Two separately
written programs confirmed full coverage from the journals. The proof
traces were discarded after checking. The author recomputed $3\,450$
distinct leaves and obtained matching proof hashes in every case. We
publish the software, journals and coverage certificate to allow recomputation
and state the assumptions on which the conclusion rests.
\end{abstract}

\maketitle
\raggedbottom
\enlargethispage{3pt}

\section{Introduction}\label{sec:intro}

\subsection{The question}
Call a closed surface in $\RR^3$ that is a finite union of planar polygons a \emph{polyhedral
surface}, and call it \emph{neighbourly} when every two of its faces share an edge. The tetrahedron
is neighbourly with four faces. Szilassi's toroidal polyhedron \cite{Szilassi1986} is neighbourly
with seven. These are the only examples reported in \cite{ArsenevaEtAl2024}. If two faces may
share more than one edge, surfaces of genus $3$ with eight faces exist
\cite{Mizhaev2026,RostVigh2026}: in both, eight pairs of faces share two edges. In the model
specified below every two faces meet in exactly one edge, which excludes such examples. We study
the next combinatorially admissible case of that model:

\begin{quote}
\textbf{Question.} Is there a closed embedded polyhedral surface in $\RR^3$ satisfying
\textup{(H1)--(H3)} below, with twelve faces, every two of which share an edge?
\end{quote}

Under (H1), pairwise adjacency forces $E=\binom{n}{2}$ edges and, as
we show in Lemma~\ref{lem:trivalent}, every vertex of such a surface has degree three, whence
$V=n(n-1)/3$ and
\[
   g \;=\; \frac{2-\chi}{2} \;=\; \frac{(n-3)(n-4)}{12}.
\]
A closed surface embedded in $\RR^3$ is orientable, so $g$ must be a non-negative integer, which
happens exactly for $n\equiv 0,3,4,7\pmod{12}$. After $4$ and $7$ the next admissible value is
$n=12$, with $V=44$, $E=66$ and genus $6$. That the corresponding \emph{combinatorial} objects exist
is classical: by the Ringel--Youngs solution of the Heawood problem
\cite{RingelYoungs1968,Ringel1974}, the complete graph $K_n$ embeds in the orientable surface of genus
$\lceil (n-3)(n-4)/12\rceil$, and when the unrounded quotient $(n-3)(n-4)/12$ is an integer --- exactly for
these $n$ --- the embedding is a triangulation. The
question is whether one of those combinatorial objects can be realized by flat faces in space
without self-intersection. For twelve faces there are $59$ combinatorial possibilities; we prove
that none of them can be realized in the model specified below.

\begin{maintheorem}[computer-assisted]\hypertarget{thmA}{}
There is no closed embedded polyhedral surface in $\RR^3$ consisting of twelve simple planar
polygonal disks with pairwise distinct supporting planes such that the intersection of any two of
them is a single common edge of both.
\end{maintheorem}

In the terminology of Section~\ref{sec:polyhedra}, a surface as in \thmA{} is exactly a
neighbourly polyhedron (Definition~\ref{def:polyhedron}) with twelve faces satisfying (H1)--(H3)
of Hypothesis~\ref{hyp:H}: distinct supporting planes make the faces maximal planar pieces of the
surface (the remark following Hypothesis~\ref{hyp:H}). So \thmA{} answers the Question negatively.

The proof has two parts. Sections~\ref{sec:polyhedra}--\ref{sec:formula} reduce the Question to
the unsatisfiability of $59$ Boolean formulas $\Phi_T$, one for each map $T$
(Corollary~\ref{cor:conditional}). \propB{}, the computer-assisted part, states that all $59$
formulas are unsatisfiable; Section~\ref{sec:status} reports the computation that establishes
it, derives \thmA{}, and states exactly what the computation rests on.

\subsection{What is known}
Dualizing a neighbourly polyhedron with $12$ faces gives a triangulation of the orientable surface of
genus $6$ with $12$ vertices in which every two vertices are joined by an edge; $12$ is the minimum
number of vertices for that surface: a triangulation with $v$ vertices has $3(v+10)$ edges,
at most $\binom v2$, which forces $v\ge12$ (see \cite{JungermanRingel1980} for the general
minimum-vertex theorem). Altshuler, Bokowski and Schuchert
\cite{AltshulerBokowskiSchuchert1996} classified these triangulations: there are exactly $59$
combinatorial types. They also proved several properties that a polyhedral realization would
have to have, and left realizability open. For the dual objects, Bokowski and Guedes de Oliveira
\cite{BokowskiGuedes2000} gave the first proof, by oriented matroids, that one of these
triangulations has no polyhedral realization (see \cite[p.~24]{BokowskiKevin2025}), and Schewe
\cite{Schewe2010} settled the question for all of them: no triangulation of the genus-$6$ surface
with $12$ vertices has a
polyhedral realization in $\RR^3$. His Theorem~1.1 follows from Proposition~1.2: none of the $59$
types admits an acyclic uniform rank-$4$ oriented matroid \emph{admissible for that triangulation}.
Admissibility excludes circuits witnessing an intersection of a triangle with a disjoint edge
(\cite[Section~2]{Schewe2010}); a SAT solver discharges this constrained combinatorial problem.

Schewe's theorem does not answer our Question. Polyhedral realizability is not preserved by
combinatorial duality: his objects are $12$ \emph{points} carrying $44$ triangular faces, ours are
$12$ \emph{planes} carrying $44$ trivalent vertices, and a realization of either does not provide a realization
of the other by combinatorial duality alone. The general question --- which complete graphs occur as face-adjacency graphs of closed
polyhedral surfaces --- is recorded as open in \cite{ArsenevaEtAl2024}. \thmA{} settles the case of twelve
faces within the conventions (H1)--(H3); it says nothing about larger numbers of faces, the
next admissible one being $n=15$.

Two computational attacks on the twelve-face question are known to us. Bokowski and Kevin~H.\
(CodeParade) \cite[Sections~4 and~8.3]{BokowskiKevin2025} describe a numerical search for
realizations of the $59$ dual types. It found no embedded realization and presents an
intersecting example in Figure~38; this is a search result, not a non-existence proof, and the
associated \textsf{NeighborlyPolyhedra} repository \cite{HackerPoet} documents further
near-misses. Under (H1)--(H3), \thmA{} shows that no such realization exists. Moki and Julio
\cite{MokiJulio2026}, in the second part of a computer-assisted study whose first version
appeared on 28 September 2026, prove that a twelve-face polyhedron in which every two faces
share exactly one edge has no non-trivial symmetry. Their method is close to ours: the signs of
the determinants of the twelve face planes and the plane at infinity, the order of vertices
along the lines of intersection, for some instances an orientation bit per face and at most one
reflex corner per vertex, and SAT refutations with checked proofs. Their formulas impose symmetry
and use three-term Grassmann--Pl\"ucker relations and an explicit layer excluding edge--face
contacts. Of the $36$ symmetric instances refuted, $25$ suffice for the proof and $11$ are
additional checks. Their DRAT proofs are checked by \texttt{drat-trim}. The asymmetric case is
left open there. \thmA{} contains the conclusion of their Part~B for polyhedra satisfying (H1)--(H3)
and removes the assumption of symmetry. The results of the present paper were obtained
independently of that work.

\subsection{Contribution}
This paper reduces the Question to a finite Boolean computation, carries the computation out,
and so answers the Question negatively. The geometric arguments are proved below; the
topological and oriented-matroid facts used in them are identified by references. The work has three parts.

\begin{enumerate}[label=(\arabic*),leftmargin=2.2em]
\item \textbf{A geometric reduction.} Every neighbourly polyhedron with twelve faces realizes one
   of exactly $59$ neighbourly maps (Theorem~\ref{thm:59}); we recompute the list by an
   exhaustive search and identify its classes, one by one, with those of the published list
   \cite{LutzManifoldPage}. Every realization may be perturbed into general position
   (Theorem~\ref{thm:genpos}), so that the signs of the $\binom{13}{4}=715$ brackets of the
   twelve face planes and the plane at infinity form a uniform rank-$4$ chirotope. Every
   geometric predicate the argument needs --- the order of points on a line, betweenness inside
   an edge, the turn at a corner, the parity of boundary crossings along a ray --- is an exact
   Boolean combination of bracket signs (Section~\ref{sec:dictionary}). For each map $T$ we construct
   a CNF formula $\Phi_T$ with five layers $S,H,A,B,I$ and a gauge. Every realization of $T$ can be
   perturbed into general position and normalized by the gauge to yield a satisfying assignment
   of $\Phi_T$ (Theorem~\ref{thm:necessity}). Layers $S$, $H$ and $A$ say that the bracket
   signs form a uniform chirotope, encoded through $78$ linear orders rather than $411\,840$
   six-literal clauses; layers $B$ and $I$ say that each face boundary is simple, that each face
   is traversed in the orientation its crossing parity forces, and that no vertex carries two
   reflex corners. Once the map and general position are fixed, the formulas use the condition
   that two faces meet only in their common edge, (R3) of Definition~\ref{def:realization}, only
   through the local vertex clauses. If all $59$ formulas are
   unsatisfiable, the Question has a negative answer (Corollary~\ref{cor:conditional}).
\item \textbf{Checkable refutations.} A formula is unsatisfiable as soon as every leaf of a finite
   tree of case splits rooted at the empty cube is refuted (Theorem~\ref{thm:coverage}). We
   describe the discipline under which the leaves are refuted and recorded, so that no solver's
   claim is accepted without a check by a formally verified proof checker
   \cite{TanHeuleMyreen2023}, and the exact controls and the separate reference by which
   the encoder is checked against this article (Section~\ref{sec:protocol}).
\item \textbf{The computation.} All $59$ formulas are unsatisfiable (\propB{}): for each of them
   a cube tree with the empty root was refuted, with $1\,385\,631$ leaves in all, and the
   software, the journals and the certificate are published so that anyone can regenerate and
   check any or all of the refutations (Section~\ref{sec:status}). With
   Corollary~\ref{cor:conditional} this proves \thmA{}.
\end{enumerate}

\subsection{What is not claimed}\label{sub:notclaimed}
\thmA{} is stated under the hypotheses (H1)--(H3), the regular polygonal-cell conventions used
throughout this paper; dropping them --- allowing faces with holes, two faces to meet in more
than one edge, or additional contacts between faces --- changes the object under study, and
those variants are not settled by these $59$ formulas (Section~\ref{sub:scope}). \thmA{} is
computer-assisted: the LRAT proofs of the leaves were checked during the computation and then
deleted, so a journal record of a refuted leaf is the attestation of the machine that wrote it
(Remark~\ref{rem:attestation}). Section~\ref{sub:restson} states exactly what \propB{} rests on
and how each part is checked.

\subsection{Organization}
Section~\ref{sec:polyhedra} fixes the hypotheses and proves the local facts: trivalence, the Euler
count, and the vertex lemma that at most one of the three corners at a vertex is reflex.
Section~\ref{sec:maps} defines neighbourly maps and realizations and proves the case list.
Section~\ref{sec:genpos} proves the general-position theorem. Section~\ref{sec:dictionary} develops
the sign dictionary. Sections~\ref{sec:chirotope} and \ref{sec:geometric} define and justify the five
layers, Section~\ref{sec:gauge} the gauge. Section~\ref{sec:formula} assembles the formula, states the
reduction and proves that refuted trees of cases cover the formula, and Section~\ref{sec:protocol}
describes the verification protocol.
Section~\ref{sec:status} states \propB{}, derives \thmA{} from it, reports the computation
that establishes it, and states exactly what it rests on and what remains to be done.
Appendix~\ref{app:numbers} contains
the numerical data, including the computation formula by formula, and
Appendix~\ref{app:software} describes the accompanying software and the published data.

\subsection*{Acknowledgement of tooling}
The accompanying implementation is written in Python with no runtime dependencies beyond the standard
library; it uses CaDiCaL \cite{BiereEtAl2024} as a proposing solver and \texttt{cake\_lpr} \cite{TanHeuleMyreen2023} as the
accepting checker. The partition heuristic follows \cite{BattlemanReevesHeule2025}.

\section{Polyhedra, hypotheses and local structure}\label{sec:polyhedra}

\begin{definition}\label{def:polyhedron}
A \emph{polyhedron} is a compact closed surface $\Sigma\subset\RR^3$ without self-intersections that
is a finite union of closed planar polygons, its \emph{faces}. Each face is a closed simple polygonal
disk and is the closure in $\Sigma$ of a maximal connected relatively open subset of $\Sigma$
contained in an affine plane. A \emph{vertex} is a point of $\Sigma$ that lies in at least three
faces, and the \emph{edges} are the straight segments of the face boundaries between successive
vertices; a point of a face boundary that lies in only two faces is not a vertex. The faces, edges
and vertices must form a finite regular cell decomposition of $\Sigma$.
Two faces are \emph{adjacent} if they share an edge. The polyhedron is \emph{neighbourly}
if every pair of faces is adjacent.
\end{definition}

Three hypotheses are used throughout. Each is a standard convention, and each marks a place where a
wider reading of the word \emph{polyhedron} would leave a case uncovered.

\begin{hypothesis}\label{hyp:H}\leavevmode
\begin{enumerate}[label=\textup{(H\arabic*)},leftmargin=3.2em]
\item The intersection of two faces is a common face of both: empty, a single common vertex, or a
   single common edge. In a neighbourly polyhedron this forces the intersection of each pair
   of faces to be exactly one common edge and implies trivalence by Lemma~\ref{lem:trivalent}.
\item Each face is a simple polygon: one boundary cycle, no holes.
\item Distinct faces have distinct supporting planes.
\end{enumerate}
\end{hypothesis}

\begin{remark}
Within the closed embedded polygonal-cell model of Definition~\ref{def:polyhedron},
maximality of faces is equivalent to requiring that no two edge-adjacent faces be coplanar.
Indeed, two
coplanar faces sharing an edge would have interiors joined through an interior point of that edge
inside a connected relatively open planar subset of $\Sigma$, contradicting maximality.
Conversely, if adjacent faces are noncoplanar, no relatively open planar subset of $\Sigma$
can contain an edge-interior point: its neighbourhood contains open portions of both
incident faces. Nor can such a subset contain a vertex, since any neighbourhood of the
vertex contains edge-interior points. Thus the connected relatively open planar patches
are contained in individual face interiors, whose closures are the faces.
For a neighbourly surface every pair is edge-adjacent, so this condition is precisely (H3).

The model in \cite[Section~1, pp.~1430--1431]{ArsenevaEtAl2024} is broader: its polygonal
complexes may have boundary and may have coplanar cells (indeed, Proposition~3.2 constructs
flat complexes). It imposes neither our maximality convention nor (H3).
The equivalence just proved applies after restricting to a closed embedded surface with
our cell conventions and excluding coplanar adjacent cells; it is not an equivalence with
that broader model. We cite its Section~2, p.~1435, for the open question about closed surfaces.
\end{remark}

\begin{lemma}[Trivalence]\label{lem:trivalent}
In a neighbourly polyhedron satisfying \textup{(H1)}, every vertex has degree three.
\end{lemma}

\begin{proof}
Let $v$ be a vertex. Because $\Sigma$ is a surface with a regular cell decomposition, the faces
incident to $v$ occur in a cyclic order around $v$, consecutive ones sharing an edge through $v$;
by Definition~\ref{def:polyhedron} there are at least three of them.
Thus the degree $d$ of $v$ is at least three. Suppose $d\ge 4$ and let
$F^i,F^j$ be two incident faces that are not consecutive in that cyclic order. Their closed sectors at
$v$ meet only in $v$, so no edge through $v$ is common to both. By neighbourliness they share an edge
$E$, necessarily not incident to $v$. Then $F^i\cap F^j$ contains the edge $E$ and also the point
$v\notin E$. By (H1) it is a single common face of both --- empty, a vertex or an edge --- and,
containing $E$, it would have to be an edge containing $E$, that is $E$ itself, since distinct edges
meet at most in endpoints. But $E$ does not contain $v$, contradicting (H1).
\end{proof}

\begin{proposition}[Euler count]\label{prop:euler}
Let $\Sigma$ be a neighbourly polyhedron with $n\ge 4$ faces satisfying \textup{(H1)}. Then
\[
  E=\binom{n}{2},\qquad V=\frac{n(n-1)}{3},\qquad
  \chi=n-\frac{n(n-1)}{6},\qquad g=\frac{(n-3)(n-4)}{12},
\]
and $g$ is a non-negative integer, so $n\equiv 0,3,4,7\pmod{12}$. For $n=12$: $V=44$, $E=66$,
$\chi=-10$ and $g=6$.
\end{proposition}

\begin{proof}
Each pair of faces shares exactly one edge and each edge lies in exactly two faces, so
$E=\binom{n}{2}$. By Lemma~\ref{lem:trivalent} every vertex has degree three, and counting
vertex--edge incidences gives $3V=2E$, whence $V=n(n-1)/3$. Then $\chi=V-E+F=n-n(n-1)/6$ and
$2-\chi=(n-3)(n-4)/6$. A compact closed surface embedded in $\RR^3$ is orientable --- a closed
non-orientable surface has torsion in $H_1(-;\mathbb{Z})$, which Alexander duality forbids for a
subspace of $\RR^3$; see \cite[\S3.3, Corollary 3.46 and the remarks following it]{Hatcher2002} ---
and it is connected, because any two faces share an edge;
so $\chi=2-2g$ with $g\in\mathbb{Z}_{\ge0}$, and $g=(n-3)(n-4)/12$. Finally $12\mid (n-3)(n-4)$ holds
exactly for $n\equiv0,3,4,7\pmod{12}$, as one checks on the twelve residues.
\end{proof}

The last local fact we need is about reflex corners. Let $v$ be a vertex of a neighbourly polyhedron,
incident to the three faces $F^f,F^g,F^h$. Near $v$ each of them is a plane wedge, and the corner of
$F^f$ at $v$ is \emph{reflex} when its interior angle exceeds $\pi$.

\begin{lemma}[At most one reflex corner]\label{lem:onereflex}
At every vertex of degree three of a polyhedron satisfying \textup{(H1)}--\textup{(H3)}, at most one
of the three corners is reflex.
\end{lemma}

\begin{proof}
Let $v$ be incident to $F^f,F^g,F^h$ and suppose the corners of $F^f$ and $F^g$ at $v$ are both
reflex. Both faces contain the edge $E(f,g)$, which lies on the line $L=h_f\cap h_g$ and has $v$ as an
endpoint; let $R$ be the ray of $L$ issuing from $v$ opposite to $E(f,g)$. Note first that
$F^f\cap F^g=E(f,g)$: by (H1) that intersection is a common face of both --- empty, a vertex or an
edge --- and it contains the edge $E(f,g)$.

Near $v$ the face $F^f$ is the wedge bounded by the germs of $E(f,g)$ and $E(f,h)$. A plane wedge has
interior angle exceeding $\pi$ if and only if its interior contains the ray opposite to each of its
two bounding rays; in particular a reflex corner of $F^f$ at $v$ puts a germ of $R$ in the interior of
$F^f$. The same applies to $F^g$. Hence $F^f\cap F^g$ contains points of $R$ other than $v$, while $E(f,g)$ meets $R$ only in $v$; a
contradiction.
\end{proof}

\begin{remark}\label{rem:octants}
The software additionally checks the local conclusion by enumerating the $256$ unions of
the eight octants cut out by three independent planes. The admissible sector-size profiles
are $(1,1,1)$ and $(1,1,3)$, occurring $16$ and $48$ times respectively; an entry $3$
means a reflex corner. The enumeration and its incidence conventions are documented with
the code. It is a supplementary check; the reduction uses the proof above.
\end{remark}

\section{Maps, realizations and the case list}\label{sec:maps}

\subsection{Neighbourly maps}

\begin{definition}\label{def:map}
A \emph{neighbourly map} on $n\ge4$ faces is a set $T$ of $3$-element subsets of $\{1,\dots,n\}$,
called \emph{vertices}, such that
\begin{enumerate}[label=\textup{(M\arabic*)},leftmargin=3.2em]
\item every pair $\{i,j\}$ lies in exactly two members of $T$, written $\Ends(i,j)=\{k,l\}$ where
   $\{i,j,k\},\{i,j,l\}\in T$; and
\item for every $f$ the \emph{link} $\link(f)$ --- the graph on $\{1,\dots,n\}\setminus\{f\}$ with
   $a\sim b$ iff $\{f,a,b\}\in T$ --- is a single cycle of length $n-1$.
\end{enumerate}
The map is \emph{orientable} when the $|T|=n(n-1)/3$ triples can be cyclically oriented so that every
ordered pair $(a,b)$ with $a\ne b$ occurs in exactly one oriented triple.
\end{definition}

Condition (M1) says $|T|=n(n-1)/3$ and makes $T$ the triangle set of a two-dimensional simplicial
complex on the labels $1,\dots,n$ in which every two labels span an edge and every edge lies in
exactly two triangles. Each link $\link(f)$ is then $2$-regular, a disjoint union of cycles, and a
label whose link has more than one cycle would be a singular point of the complex. Condition (M2)
excludes such points: it makes the complex a triangulation of a closed surface. The following lemma
is what lets us pass from geometry to $T$.

\begin{lemma}\label{lem:inducedmap}
Let $\Sigma$ be a neighbourly polyhedron with $n$ faces satisfying \textup{(H1)}--\textup{(H2)}, its
faces labelled $1,\dots,n$. Then the set $T$ of triples of faces meeting at a vertex is a neighbourly
map on $n$ faces, and distinct vertices give distinct triples.
\end{lemma}

\begin{proof}
By Lemma~\ref{lem:trivalent} each vertex is incident to exactly three faces, so each vertex gives a
$3$-subset. Each pair $\{i,j\}$ shares exactly one edge, and that edge has exactly two endpoints, so
$\{i,j\}$ lies in exactly two triples counted with multiplicity: (M1) holds once we know the triples
of distinct vertices are distinct. Suppose $v\ne w$ were vertices with the same incident faces
$\{f,g,h\}$. Then $v$ and $w$ are both endpoints of the edge $E(f,g)$, and likewise of $E(f,h)$ and
of $E(g,h)$. Three distinct straight segments cannot have the same pair of endpoints, so two of these
edges coincide, contradicting the regularity of the cell decomposition. Finally (M2) is the statement
that the faces around a fixed face $f$ close up into one cycle, which holds because the boundary of
the disk $F^f$ is a single closed polygon whose edges are $E(f,u)$, $u\ne f$, each consecutive pair
meeting at a vertex.
\end{proof}

\subsection{Realizations}
Write a plane as its covector: $h=\{x\in\RR^3: q\cdot(x,1)=0\}$ with
$q=(a,b,c,d)\in\RR^4$, $(a,b,c)\ne 0$; its \emph{normal} is $n(q)=(a,b,c)$. Adjoin the
\emph{plane at infinity} $q_0=(0,0,0,1)$, which no affine point satisfies. For a $4$-subset
$S\subseteq\{0,1,\dots,n\}$ let
\[
  \bra{S} \;=\; \dett\big(q_s\big)_{s\in S}
\]
with the rows taken in increasing order of the labels; for an ordered tuple the bracket changes sign
with the parity of the permutation. Write $P_{ijk}=h_i\cap h_j\cap h_k$ when that intersection is a
single point and $L_{ij}=h_i\cap h_j$ when that intersection is a line.

\begin{definition}\label{def:realization}
A \emph{realization} of a neighbourly map $T$ on $n$ faces is a tuple $q=(q_1,\dots,q_n)$ of covectors
such that, writing $E(i,j)$ for the segment of $L_{ij}$ between $P_{ij k}$ and $P_{ij l}$ with
$\{k,l\}=\Ends(i,j)$, and $F^f$ for the closed region bounded in $h_f$ by the closed polygon with
vertex sequence $\big(P_{f,u,\,\link\text{-successor of }u}\big)_{u\in\link(f)}$:
\begin{enumerate}[label=\textup{(R\arabic*)},leftmargin=3.2em]
\item for every $\{i,j,k\}\in T$ the normals $n(q_i),n(q_j),n(q_k)$ are linearly independent, so
  $P_{ijk}$ exists, and the $n(n-1)/3$ points so obtained are pairwise distinct;
\item for every $f$ the polygon above is simple, so $F^f$ is a closed disk;
\item $F^i\cap F^j=E(i,j)$ for all $i\ne j$; and
\item the planes $h_1,\dots,h_n$ are pairwise distinct.
\end{enumerate}
\end{definition}

\begin{lemma}\label{lem:bridge}
The union $\Sigma=\bigcup_f F^f$ of the faces of a realization of a neighbourly map $T$ is a
neighbourly polyhedron with $n$ faces satisfying \textup{(H1)}--\textup{(H3)}, whose induced map is
$T$. Conversely every such polyhedron, with its faces labelled, arises this way from the tuple of its
supporting covectors.
\end{lemma}

\begin{proof}
Let $q$ be a realization. Each $F^f$ is a closed disk by (R2), and two of them meet exactly in the
common edge $E(i,j)$ by (R3), which is an edge of both by construction.
No fourth face $F^i$ contains a vertex $P_{fgh}$: by (R3) this point would lie on the three distinct
boundary edges $E(i,f),E(i,g),E(i,h)$ of the simple polygon $F^i$, whereas a point of a simple polygon
belongs to at most two of its edges.
Nor can a third face $F^k$ meet the relative interior of $E(i,j)$: by (R3) the point would lie
on both $E(k,i)$ and $E(k,j)$, which by (R2) can meet only at their common polygon vertex
$P_{ijk}$, an endpoint of $E(i,j)$.
So the points that lie in at least three faces are the points $P_{fgh}$ with $\{f,g,h\}\in T$,
and consequently the edges are exactly
the segments $E(i,j)$. Thus (H1) holds and the faces are pairwise adjacent.
(H2) is (R2) and (H3) is (R4). $\Sigma$ is compact and closed as a finite union
of disks whose boundary edges are each shared by exactly two of them. It is a $2$-manifold: an
interior point of a face has a disk neighbourhood; a point in the relative interior of $E(i,j)$ has a
neighbourhood consisting of two half-disks glued along a segment; and at a vertex $P_{fgh}$ the three
wedges of $F^f,F^g,F^h$ meet pairwise in the germs of $E(f,g),E(f,h),E(g,h)$, so the link of the
vertex in $\Sigma$ is a triangle, that is, a circle. The relative interior of each $F^f$ is a
connected relatively open planar subset of $\Sigma$. Every relatively open neighbourhood in
$\Sigma$ of a point of $\partial F^f$ contains two-dimensional pieces of two incident faces with
distinct supporting planes, by (R4), and therefore is not planar. Thus this interior is maximal
among connected relatively open planar subsets of $\Sigma$, and its closure is $F^f$.
Conversely, a neighbourly polyhedron with labelled faces gives covectors $q_i$ of its supporting
planes, and Lemma~\ref{lem:inducedmap} gives the map. At an incident triple,
the three normals are linearly independent. Indeed, otherwise their rank is two:
the planes are distinct and pass through the same vertex. Their pairwise intersection
lines would then coincide. The three distinct incident edge germs would lie on the
two rays of that line, forcing two germs to overlap, contrary to the regular embedded
cell structure. Thus each incident triple meets at a unique point, and the vertex of $\Sigma$ with
incident faces $\{i,j,k\}$ is $P_{ijk}$; by Lemma~\ref{lem:inducedmap} these $n(n-1)/3$ vertices are
distinct, which is (R1). The common edge of $F^i$ and $F^j$ lies on $L_{ij}$ and its endpoints are the
two vertices whose triples contain $\{i,j\}$, so it is the segment $E(i,j)$ of
Definition~\ref{def:realization}. As in the proof of Lemma~\ref{lem:inducedmap}, the boundary of the
face $F^f$ consists of the edges $E(f,u)$, $u\ne f$, consecutive ones meeting at the vertices
$P_{f,u,\mathrm{succ}(u)}$ in the order of $\link(f)$; it is therefore the polygon of
Definition~\ref{def:realization}, which is simple by (H2), and the face, a closed disk in $h_f$, is the
region that polygon bounds. This is (R2), and the regions $F^f$ of the definition are the faces of
$\Sigma$. By (H1) the intersection $F^i\cap F^j$ is a single common face of both; it contains the edge
$E(i,j)$, and distinct edges meet at most in endpoints, so $F^i\cap F^j=E(i,j)$, which is (R3).
Finally (R4) is (H3).
\end{proof}

\subsection{The case list}

\begin{lemma}[Oriented form]\label{lem:oriented}
Let $n\ge4$ and let $\vec T$ be a set of $n(n-1)/3$ cyclically ordered triples containing every ordered pair $(a,b)$,
$a\ne b$, in exactly one triple. Then the underlying sets of $\vec T$ satisfy \textup{(M1)} and
\textup{(M2)} if and only if for every $v$ the map $\sigma_v\colon b\mapsto c$, where
$(v,b,c)\in\vec T$, is an $(n-1)$-cycle on $\{1,\dots,n\}\setminus\{v\}$. The orientable
neighbourly maps on $n$ faces are exactly the sets of underlying sets of such $\vec T$.
\end{lemma}

\begin{proof}
In both directions, $\sigma_v$ is a permutation of the $n-1$ elements other than $v$, because each
ordered pair $(v,b)$ lies in exactly one member of $\vec T$.

Suppose every $\sigma_v$ is an $(n-1)$-cycle. Then no $\sigma_v$ has a $2$-cycle, so no triple occurs
in $\vec T$ with both of its cyclic orders: from $(a,b,c)$ and $(a,c,b)$ we would get $\sigma_a(b)=c$
and $\sigma_a(c)=b$. Hence the $n(n-1)/3$ underlying sets are distinct, and because the two ordered
versions of an unordered pair lie in two different members of $\vec T$, every unordered pair lies in
exactly two of those sets: that is (M1). The cycles of $\sigma_v$ are the connected components of
$\link(v)$, so (M2) holds as well.

Conversely, suppose the underlying sets satisfy (M1) and (M2). Counting pair--triple incidences, (M1)
forces exactly $n(n-1)/3$ underlying sets, so no triple occurs in $\vec T$ twice and no $\sigma_v$
has a $2$-cycle; the cycles of $\sigma_v$ are then the components of $\link(v)$, and (M2) says
precisely that $\sigma_v$ is an $(n-1)$-cycle.

Finally, a coherent orientation of the triangles of a triangulated closed surface induces on each edge
the two opposite directions from its two incident triangles, which is exactly the condition that every
ordered pair occurs once; conversely such a set of oriented triples orients the dual surface. So the
orientable neighbourly maps are exactly those obtained this way.
\end{proof}

\begin{lemma}[Framing count]\label{lem:framing}
For this count only, label the faces $0,1,\dots,n-1$. Let $\mathcal{N}_n$ be the set of
\emph{orientable} neighbourly maps with these labels whose link at $0$ is the cycle $(1,2,\dots,n-1)$. Then
\[
  |\mathcal{N}_n| \;=\; \sum_{C}\frac{2n(n-1)}{|\Aut(C)|},
\]
the sum being over isomorphism classes $C$ of orientable neighbourly maps on $n$ faces. Moreover any isomorphism
between two members of $\mathcal{N}_n$ is determined by the image of the label $0$ together with the
rotation or reflection it induces on the link of $0$, so at most $2n(n-1)$ relabellings have to be
tried to decide isomorphism.
\end{lemma}

\begin{proof}
Orientability is invariant under relabelling, so it is enough to argue inside one class. Fix a class
$C$ with representative $M_0$ and $a=|\Aut(C)|$. The labelled maps in $C$ are the
$M_0^{\sigma}$, $\sigma\in S_n$, and $M_0^{\sigma}=M_0^{\tau}$ exactly when $\sigma\tau^{-1}\in\Aut$.
Because the map is neighbourly, the link of a face $v$ of $M_0$ contains all other $n-1$
face labels. Thus a relabelling $\sigma$ with $M_0^\sigma\in\mathcal N_n$ is determined by the face
$v=\sigma^{-1}(0)$ --- $n$ choices --- together with a bijection from $\link(v)$ to
$\{1,\dots,n-1\}$ carrying the link cycle of $v$ to $(1,2,\dots,n-1)$, of which there are exactly
$2(n-1)$, one for each starting point and direction. Hence $2n(n-1)$ relabellings, and the members of
$\mathcal N_n$ they produce are counted $a$ times each. The last claim is the same computation read
backwards.
\end{proof}

\begin{remark}
Non-orientable neighbourly maps on twelve faces also exist:
\cite[Theorem~4]{EllinghamStephens2005} enumerates triangular embeddings of $K_{12}$
on the non-orientable surface of the same Euler characteristic.
This is why orientability is part of the definition of $\mathcal{N}_n$. They are
irrelevant here, because the surface of a polyhedron is orientable
(Proposition~\ref{prop:euler}).
\end{remark}

\begin{theorem}[Case list]\label{thm:59}
Every neighbourly polyhedron with twelve faces satisfying \textup{(H1)}--\textup{(H3)} induces one of
exactly $59$ pairwise non-isomorphic orientable neighbourly maps on twelve faces.
\end{theorem}

\begin{proof}
By Lemma~\ref{lem:inducedmap} the polyhedron induces a neighbourly map $T$.
Its dual is a triangulation with twelve vertices and complete edge graph $K_{12}$.
It is orientable of genus $6$ by Proposition~\ref{prop:euler}, since it carries the
dual cell structure of the same surface. The classification of
\cite{AltshulerBokowskiSchuchert1996}, also reproduced in
\cite[Theorem 4]{EllinghamStephens2005}, gives exactly $59$ isomorphism classes
of these orientable triangulations. Taking their combinatorial duals gives the claim.
\end{proof}

\paragraph{Recomputing the representatives.}
The implementation enumerates these maps without reading an external list.
Lemma~\ref{lem:oriented} reduces the search to cyclically oriented triples covering
each ordered pair once. Fix the oriented link of one label to $(1,2,\dots,11)$,
as allowed by Lemma~\ref{lem:framing}; this fixes eleven of the forty-four triples.
At each step choose an uncovered ordered pair $(a,b)$ and try every third label $c$
for which $(b,c)$ and $(c,a)$ are also uncovered. Reject an addition if it closes
any partial link permutation into a cycle shorter than $11$.

These rejections lose no completion: an ordered pair cannot be covered twice,
and a closed proper link cycle cannot later be extended to a single $11$-cycle.
Conversely, every completed branch covers every ordered pair and has a single
cycle at every label, so Lemma~\ref{lem:oriented} makes it an orientable map.
Every target map has a labelling with the fixed link and a unique coherent
orientation extending that link; at each chosen pair its next triple is among
the candidates. Induction therefore shows that the search visits every such
map. At most forty-four triples are placed, so the search is finite.
Canonicalization tries the $264$ relabellings of Lemma~\ref{lem:framing}.
The implemented search returns $12\,144$ framed maps in $59$ classes and checks
that their canonical forms are exactly those of the shipped matrices.
Appendix~\ref{app:numbers} gives the automorphism counts as reproducibility checks.

\paragraph{Identification with the published list.}
The formulas use the $59$ matrices shipped with this project, in the project's
own numbering. Their duals are also exactly the $59$ triangulations listed by
Lutz \cite{LutzManifoldPage}. For each entry of that list, the accompanying data
give a bijection of the twelve labels taking one shipped map to that entry;
every map is used once. Applying these bijections reproduces the published facet
lists, whose normalized SHA-256 is recorded with the comparison. This check
uses the explicit bijections, not the enumeration's canonicalization algorithm.
The Manifold Page cites \cite{SulankeLutz2009,EllinghamStephens2005} for its
twelve-vertex enumerations. No external list is needed to generate the formulas
or to rerun the census.

Thus the classification supplies the completeness theorem, the search supplies
a reproducible recomputation, and the explicit correspondence identifies the
concrete input data with a published list. Agreement of counts alone would not
identify the maps. The orbit identity and the small-size controls test the
implementation; they are not the completeness argument. The classification
itself is an existing computational classification, not a new classification
proved by the SAT computation reported in Section~\ref{sec:status}.

\section{General position}\label{sec:genpos}

Everything that follows reads a realization through the signs of its brackets, which requires those
signs to be non-zero.

\begin{hypothesis}[General position]\label{hyp:G}\leavevmode
\begin{enumerate}[label=\textup{(G)},leftmargin=3.2em]
\item $\bra{S}\ne0$ for every $4$-subset $S\subseteq\{0,1,\dots,n\}$.
\end{enumerate}
\end{hypothesis}

Geometrically: no four of the $n+1$ covectors are linearly dependent. The brackets containing $0$ say
that any three of the planes $h_1,\dots,h_n$ meet in exactly one affine point, because
$\bra{0,i,j,k}=-\dett(n_i,n_j,n_k)$ by Lemma~\ref{lem:cofactor}; the brackets not containing $0$ say
that no four of the planes share a point of projective space --- no four pass through a common affine
point, and no four are parallel to a common direction. For $n=12$ that is $220$ conditions of the
first kind and $495$ of the second.

\begin{theorem}[Reduction to general position]\label{thm:genpos}
Every neighbourly map admitting a realization satisfying \textup{(R1)}--\textup{(R4)} also admits
one satisfying \textup{(G)}.
\end{theorem}

The main point is to preserve the embedded surface when its supporting planes move. We use an
auxiliary triangulation and the following elementary stability fact; compare
\cite[Section 2, Lemmas 2.1--2.2]{Lazarus2020}. The triangulation is used only in this proof and
does not change the faces of the map or the Boolean encoding.

\begin{lemma}[Stability of a finite triangulation]\label{lem:plstability}
Let $K$ be a finite geometric simplicial complex in $\RR^d$. Every sufficiently small displacement
of its vertices extends, affinely on each simplex, to an embedding $F\colon |K|\to\RR^d$.
\end{lemma}

\begin{proof}
First, such a map is injective if the images of every two simplices with disjoint vertex sets
are disjoint. To see this, suppose $F(x)=F(y)$ for distinct $x,y\in |K|$. Write their barycentric
coordinates as $(\alpha_v)$ and $(\beta_v)$ over the vertices of $K$, with zero coefficients
outside their supporting simplices. The coefficients $c_v=\alpha_v-\beta_v$ are not all zero
and satisfy
\[
  \sum_v c_v=0,\qquad \sum_v c_v F(v)=0.
\]
The positive coefficients are supported on a face of the simplex supporting $x$, and the
negative coefficients on a face of the simplex supporting $y$. These two faces have disjoint
vertex sets. Dividing by $\sum_{c_v>0}c_v=-\sum_{c_v<0}c_v>0$ gives a point in both images,
a contradiction.

In the original geometric complex, any two simplices with disjoint vertex sets are disjoint
compact sets, hence at positive distance. If there are such pairs, let $\delta>0$ be the minimum
of their finitely many distances. Move every vertex by less than $\delta/3$. A point of any
simplex, expressed as a convex combination of its vertices, moves by less than $\delta/3$;
therefore the images of each such pair remain disjoint. The criterion above proves injectivity.
If there are no such pairs, the criterion applies without a distance bound. The affine pieces
agree on common faces, so $F$ is continuous; compactness of $|K|$ makes it an embedding.
\end{proof}

\begin{proof}[Proof of Theorem~\ref{thm:genpos}]
Fix a realization $q^*=(q_1^*,\dots,q_n^*)$. Triangulate each of its simple polygonal faces by
diagonals, using its existing vertices and nondegenerate triangles. Such a triangulation exists
also for nonconvex simple polygons \cite{Meisters1975}. By (R3), the triangulations fit together
along the original edges to form a finite geometric simplicial complex $K$: two faces $i\ne j$ meet
only in the segment $E(i,j)$, an edge of both polygons that no triangulation subdivides, and a
triangle of either face meets that segment in the empty set, in one endpoint, or in the whole
segment as one of its edges; so a triangle of face $i$ and a triangle of face $j$ meet in a common
face. Let $K_f$ be the subcomplex triangulating face $f$.

For $q$ close to $q^*$, move each original vertex $v=\{i,j,k\}\in T$ to
\[
  p_v(q)=P_{ijk}(q)=h_i(q)\cap h_j(q)\cap h_k(q).
\]
These points exist and depend continuously on $q$: the incident normal determinants are nonzero
at $q^*$ by (R1), and Cramer's rule applies in a neighbourhood. There are finitely many vertices,
so Lemma~\ref{lem:plstability} shows that the resulting affine map $F_q$ on $K$ is an embedding
for all sufficiently close $q$.

Every vertex of $K_f$ lies in $h_f(q)$ after the displacement. Thus $F_q(|K_f|)$ is an embedded
planar disk with the prescribed boundary polygon, and equals the closed region bounded by that
polygon. Indeed, $F_q$ maps the boundary circle of $|K_f|$ injectively onto that polygon, which is
therefore simple, and by invariance of domain it maps the interior of $|K_f|$ onto an open subset
of the plane $h_f(q)$; this set is connected, bounded and closed in the complement of the
polygon, so it is the bounded component of that complement. In particular, (R2) holds.
Injectivity gives, for $i\ne j$,
\[
  F_q(|K_i|)\cap F_q(|K_j|)
  =F_q\bigl(|K_i|\cap |K_j|\bigr)=E(i,j)(q),
\]
which is (R3). The incident normal determinants remain nonzero, and distinct vertices remain
distinct by injectivity, giving (R1). The normals remain nonzero and the supporting planes
remain pairwise distinct by continuity, giving (R4). Hence a whole neighbourhood of $q^*$ in
$Q=(\RR^4)^n$ consists of realizations of the same map.

For each $4$-subset $S\subseteq\{0,1,\dots,n\}$, the bracket $\bra{S}$ is a nonzero polynomial
on $Q$, with $q_0=(0,0,0,1)$ fixed. Indeed, its value can be made nonzero by choosing the four
rows to be a basis of $\RR^4$; when $0\in S$, choose the other rows to be $e_1,e_2,e_3$.
The product of these finitely many polynomials is nonzero, so its zero set contains no open ball.
The neighbourhood just obtained therefore contains a realization at which all brackets are
nonzero, as required.
\end{proof}

\begin{remark}
The argument also shows that the new realization can be chosen arbitrarily close to the original
one. It moves the supporting planes and derives the vertices from their intersections; arbitrary
independent vertex displacements would not preserve the planarity of the original faces.
\end{remark}

We record two local geometric facts used in the sign dictionary below; in them $q^{*}$ is any
realization of $T$.

\begin{lemma}[Nondegeneracy is open]\label{lem:step1}
At $q^{*}$ the normals $n(q_i),n(q_j),n(q_k)$ are independent for every $\{i,j,k\}\in T$ and
$n(q_i),n(q_j)$ are independent for every $i\ne j$. Consequently, on a neighbourhood of $q^{*}$ the
vertex maps $q\mapsto P_{ijk}(q)$ and the line maps $q\mapsto L_{ij}(q)$ are real-analytic, and all
vertices stay inside one fixed ball.
\end{lemma}

\begin{proof}
Independence at a vertex is (R1). For a pair, if $n(q_i)$ and $n(q_j)$ were parallel the planes
would be equal, excluded by (R4), or disjoint, and then $E(i,j)\subseteq h_i\cap h_j$ could not be a
segment. Both conditions are the non-vanishing of a determinant, hence open, and on the set where they
hold Cramer's rule expresses $P_{ijk}$ and a direction vector and base point of $L_{ij}$ as rational
functions of $q$ with non-vanishing denominators.
\end{proof}

\begin{lemma}[No straight angles]\label{lem:step2}
At $q^{*}$ no three consecutive vertices of a face polygon are collinear. Hence on a neighbourhood the
turn at every corner is non-zero and of constant sign.
\end{lemma}

\begin{proof}
Three consecutive vertices of the polygon of $f$ are $P_{f,a,x}$, $P_{f,a,b}$, $P_{f,b,y}$ with $a,b$
consecutive in $\link(f)$. The first two lie on $L_{fa}$ and are distinct by (R1); the last two lie on
$L_{fb}$ and are distinct. If the three were collinear, the line through them would equal both
$L_{fa}$ and $L_{fb}$, so $h_f,h_a,h_b$ would share a line and their normals would be dependent,
contradicting Lemma~\ref{lem:step1}. The turn at a corner is a continuous function of $q$ which is
non-zero at $q^{*}$, hence of constant sign nearby.
\end{proof}

\begin{convention}\label{conv:genpos}
From now on all realizations are assumed to satisfy \textup{(G)}. By Theorem~\ref{thm:genpos} this
loses no map: if some map is realizable at all, it is realizable in general position.
\end{convention}

\section{The sign dictionary}\label{sec:dictionary}

Throughout this section $q$ is a realization of a neighbourly map $T$ on $n$ faces satisfying (G). For
a covector $q_u$ write $h_u(x)=q_u\cdot(x,1)$ for the affine form whose zero set is the plane, and
$n_u=n(q_u)$ for its normal. For $S$ a $4$-subset of $\{0,1,\dots,n\}$ put
\[
  X_S=\begin{cases}1,&\bra{S}<0,\\ 0,&\bra{S}>0,\end{cases}
\]
which is defined by (G); for an ordered tuple, $X$ changes by the parity of the permutation, so
$X_{\sigma(S)}=X_S\xor\operatorname{par}(\sigma)$. All the identities below are exact, and all of them
express a geometric predicate as an $\FF$-linear or small Boolean function of the $\binom{n+1}{4}$
bits $X_S$.

\subsection{Two cofactor identities}

\begin{lemma}\label{lem:cofactor}
For distinct $i,j,k,l\in\{1,\dots,n\}$ with $n_i,n_j,n_k$ independent,
\[
  \bra{0,i,j,k}=-\dett(n_i,n_j,n_k),
  \qquad
  \bra{i,j,k,l}=\dett(n_i,n_j,n_k)\,h_l(P_{ijk}).
\]
\end{lemma}

\begin{proof}
The first is the expansion of the determinant along the row $q_0=(0,0,0,1)$, whose only non-zero entry
sits in the last column with sign $(-1)^{1+4}$. For the second, change affine coordinates by
$y=x-P_{ijk}$. A covector $q_u=(n_u,d_u)$ becomes $(n_u,h_u(P_{ijk}))$, because
$q_u\cdot(x,1)=n_u\cdot y+h_u(P_{ijk})$; this is right multiplication of the row by a unipotent matrix,
so the $4\times4$ determinant is unchanged. In the new coordinates the first three rows have last
entry $0$, and expanding along the last column leaves
$h_l(P_{ijk})\cdot\dett(n_i,n_j,n_k)$.
\end{proof}

\subsection{Order along a line}
Fix $i\ne j$ and orient the line $L_{ij}$ by the direction $d_{ij}=n_i\times n_j$, which is non-zero by
Lemma~\ref{lem:step1}. The other $n-2$ planes mark $n-2$ points $P_{ijk}$ on it, pairwise distinct by
(G). Let $\Ord(i,j;k,l)=1$ when $P_{ijk}$ precedes $P_{ijl}$ in that direction, and $0$ otherwise.

\begin{theorem}[Order bits]\label{thm:order}
For all distinct $i,j,k,l\in\{1,\dots,n\}$,
\[
   \Ord(i,j;k,l)\;=\;X_{0ijk}\xor X_{0ijl}\xor X_{ijkl}.
\]
\end{theorem}

\begin{proof}
Write $D_{ijk}=\dett(n_i,n_j,n_k)$ and $P_{ijl}-P_{ijk}=t\,d_{ij}$; then $\Ord(i,j;k,l)=[t>0]$. Since
$h_l(P_{ijl})=0$ and $n_l\cdot d_{ij}=\dett(n_l,n_i,n_j)=D_{ijl}$,
\[
  h_l(P_{ijk})=h_l\big(P_{ijl}-t\,d_{ij}\big)=-t\,D_{ijl},
\]
so Lemma~\ref{lem:cofactor} gives $\bra{i,j,k,l}=-t\,D_{ijk}D_{ijl}$ and
$\bra{0,i,j,k}=-D_{ijk}$, $\bra{0,i,j,l}=-D_{ijl}$. All factors are non-zero by (G). Writing
$\alpha=[D_{ijk}<0]$, $\beta=[D_{ijl}<0]$ and $\gamma=[t<0]$ we get $X_{0ijk}=1\xor\alpha$,
$X_{0ijl}=1\xor\beta$ and $X_{ijkl}=(1\xor\gamma)\xor\alpha\xor\beta$, because the sign bit of a
product is the sum of the sign bits. Adding the three gives $1\xor\gamma=[t>0]$.
\end{proof}

\begin{remark}[Why a $0$ appears]\label{rem:cut}
A projective line carries no linear order; what a rank-$4$ chirotope gives on $L_{ij}$ is a
\emph{circular} order of the marked points. Removing one point turns it into a linear order, and the
point removed in Theorem~\ref{thm:order} is the line's own point at infinity, $P_{0ij}$. This is why
the element $0$ occurs in the formula, and recognizing it is what makes Layer $A$ of
Section~\ref{sec:chirotope} possible.
\end{remark}

\subsection{Betweenness inside an edge}

\begin{definition}\label{def:onb}
For $i\ne j$ with $\Ends(i,j)=\{z_0,z_1\}$ and $u\notin\{i,j,z_0,z_1\}$ put
\[
   \OnB(i,j;u)\;=\;\Ord(i,j;z_0,u)\xor\Ord(i,j;z_1,u).
\]
\end{definition}

\begin{lemma}\label{lem:onb}
$\OnB(i,j;u)=1$ if and only if $P_{iju}$ lies in the relative interior of the edge $E(i,j)$.
\end{lemma}

\begin{proof}
$E(i,j)$ is the segment of $L_{ij}$ between $P_{ijz_0}$ and $P_{ijz_1}$. In a strict total order,
exactly one of the two endpoints precedes a given point precisely when that point lies strictly
between them; by (G) the point $P_{iju}$ coincides with neither endpoint, since that would make four
planes concurrent.
\end{proof}

\begin{lemma}[Cyclic adjacency]\label{lem:adjacency}
Two edges $E(f,a)$ and $E(f,b)$ of the face $f$ are consecutive in the boundary polygon of $F^f$ if
and only if $\{f,a,b\}\in T$, and then they meet exactly at the vertex $P_{fab}$.
\end{lemma}

\begin{proof}
By construction the boundary polygon of $F^f$ visits the faces of $\link(f)$ in the cyclic order of
that link, and $a,b$ are adjacent in $\link(f)$ exactly when $\{f,a,b\}\in T$
(Definition~\ref{def:map}). Consecutive edges meet at the corresponding vertex, and only there by
simplicity of the polygon.
\end{proof}

\subsection{Turns, orientation and reflex corners}
Let $a,b$ be consecutive in $\link(f)$, in the direction of a fixed traversal of the link cycle, and
let $v=P_{fab}$ be the corner between the edges $E(f,a)$ and $E(f,b)$. Let $x$ be the third face at the
other endpoint of $E(f,a)$ and $y$ the third face at the other endpoint of $E(f,b)$, that is
$\Ends(f,a)=\{b,x\}$ and $\Ends(f,b)=\{a,y\}$. Put
\[
   u_{\mathrm{in}}=v-P_{fax},\qquad u_{\mathrm{out}}=P_{fby}-v,\qquad
   w(f;a,b)=\big(u_{\mathrm{in}}\times u_{\mathrm{out}}\big)\cdot n_f .
\]
By Lemma~\ref{lem:step2}, $w(f;a,b)\ne0$.

\begin{lemma}[Turn bits]\label{lem:turn}
$\big[w(f;a,b)<0\big]\;=\;1\xor\Ord(f,a;x,b)\xor\Ord(f,b;a,y)\xor X_{0fab}$.
\end{lemma}

\begin{proof}
Orient $L_{fa}$ by $d_{fa}=n_f\times n_a$, the direction used in Theorem~\ref{thm:order}. Then
$u_{\mathrm{in}}=s\,d_{fa}$ with $[s<0]=1\xor\Ord(f,a;x,b)$, because $\Ord(f,a;x,b)=[P_{fax}<P_{fab}]$
and $u_{\mathrm{in}}=P_{fab}-P_{fax}$. Likewise $u_{\mathrm{out}}=t\,d_{fb}$ with
$[t<0]=1\xor\Ord(f,b;a,y)$. From the identity $(A\times B)\times(A\times C)=\dett(A,B,C)\,A$,
\[
  \big(d_{fa}\times d_{fb}\big)\cdot n_f=\big((n_f\times n_a)\times(n_f\times n_b)\big)\cdot n_f
  =\dett(n_f,n_a,n_b)\,\lVert n_f\rVert^{2},
\]
and $\dett(n_f,n_a,n_b)=-\bra{0,f,a,b}$ by Lemma~\ref{lem:cofactor}, so
$[\dett(n_f,n_a,n_b)<0]=1\xor X_{0fab}$. Since $w=s\,t\,(d_{fa}\times d_{fb})\cdot n_f$ and the sign
bit of a product is the sum of the sign bits,
\[
 [w<0]=(1\xor\Ord(f,a;x,b))\xor(1\xor\Ord(f,b;a,y))\xor(1\xor X_{0fab}),
\]
which is the claim.
\end{proof}

\begin{lemma}[One orientation bit per face]\label{lem:sf}
For the fixed realization and the chosen traversal of each face $f$, there is a single bit
$s_f\in\FF$ such that for every corner $(a,b)$ of $f$
\[
   \refl(f;a,b)\;:=\;\big[w(f;a,b)<0\big]\xor s_f
\]
equals $1$ exactly when the interior angle of $F^f$ at $P_{fab}$ exceeds $\pi$. We write
$\refl(f;a,b)$ also when the pair is given in the opposite order, meaning the same bit: the pair is
normalized to link-cycle order before the formula of Lemma~\ref{lem:turn} is applied.
\end{lemma}

\begin{proof}
Orient the plane $h_f$ by $n_f$. A simple closed polygon in an oriented plane is traversed either
positively or negatively; let $s_f=0$ in the first case and $s_f=1$ in the second. For a positively
traversed simple polygon the interior angle at a corner exceeds $\pi$ exactly when the turn from the
incoming to the outgoing direction is negative, that is when $w<0$; for a negatively traversed one the
condition is $w>0$. Both cases are summarized by $[w<0]\xor s_f$. The bit $s_f$ does not depend on the
corner, because the traversal direction is a property of the polygon.
\end{proof}

\begin{remark}[An easy way to get this wrong]\label{rem:order-matters}
Both sides of Lemma~\ref{lem:turn} change under exchanging $a$ and $b$: the corner is the same, but the
formula computes the complement. The predicate ``this corner is reflex'' is symmetric while its
expression is antisymmetric, and the two are reconciled only by always writing the pair in the
direction of the link traversal. An implementation that reaches a corner in the other order produces a
well-formed formula that encodes something else.
\end{remark}

\begin{lemma}[Crossing parity fixes the orientation]\label{lem:parity}
Let $f$ be a face, $g\in\link(f)$, $\Ends(f,g)=\{z_0,z_1\}$ and $V=P_{f,g,z_1}$. For
$v\notin\{f,g,z_0,z_1\}$ put
\[
   C_v=\OnB(f,v;g),\qquad B_v=\Ord(f,g;z_1,z_0)\xor\Ord(f,g;z_1,v).
\]
Then the corner of $F^f$ at $V$ is reflex if and only if $\bigoplus_{v} C_v\wedge B_v=1$.
\end{lemma}

\begin{proof}
Let $R$ be the open ray of $L_{fg}$ issuing from $V$ in the direction opposite to the edge $E(f,g)$;
thus $B_v=1$ says exactly that the point $P_{fgv}$, which is where the line $L_{fv}$ meets $L_{fg}$,
lies on $R$: indeed $B_v$ is the exclusive or of $[V<P_{fgz_0}]$ and $[V<P_{fgv}]$, which says that
$P_{fgv}$ and the other endpoint $P_{fgz_0}$ of $E(f,g)$ lie on opposite sides of $V$.

A plane wedge contains the ray opposite to each of its bounding rays if and only if its angle exceeds
$\pi$. Near $V$ the region $F^f$ is the wedge bounded by the germs of $E(f,g)$ and $E(f,z_1)$, and $R$
is opposite to the first of those germs, so a point $V+\varepsilon\,d\in R$ with $\varepsilon>0$ small
lies in $F^f$ exactly when the corner at $V$ is reflex.

Follow $R$ from $V$ to infinity. Both endpoints of $E(f,g)$ lie outside the open ray $R$.
Any other vertex $P_{fab}$ of $\partial F^f$ on $L_{fg}$ would lie on the four distinct
planes $h_f,h_g,h_a,h_b$, contrary to (G). The edges $E(f,z_1)$ and $E(f,z_0)$ meet
$L_{fg}$ only at the respective endpoints $V$ and $P_{fgz_0}$, and $E(f,g)$ itself misses $R$.

For $v\notin\{f,g,z_0,z_1\}$ the supporting line $L_{fv}$ meets $L_{fg}$ transversely
at $P_{fgv}$ by (G). This point lies on $R$ if and only if $B_v=1$, and in the relative
interior of $E(f,v)$ if and only if $C_v=1$ (Lemma~\ref{lem:onb}). Thus $R$ crosses
$E(f,v)$ if and only if $C_v\wedge B_v=1$. Since $F^f$ is bounded and membership
changes at each transverse crossing, the membership bit at $V+\varepsilon d$ for
sufficiently small $\varepsilon>0$ is $\bigoplus_v(C_v\wedge B_v)$.
\end{proof}

\begin{remark}
Lemma~\ref{lem:parity} is what removes the last free bit from the encoding. By Lemma~\ref{lem:sf} the
reflexness of a corner is a bracket expression \emph{up to} the unknown $s_f$; Lemma~\ref{lem:parity}
computes one particular corner's reflexness from brackets alone, which determines $s_f$ and hence all
eleven corners of that face. Without the parity equation, the corner definitions alone
would leave $s_f$ undetermined for fixed bracket signs.
\end{remark}

\section{The chirotope layers \texorpdfstring{$S$, $H$ and $A$}{S, H and A}}\label{sec:chirotope}

\subsection{Contractions and the cut order}
For a pair $\{i,j\}\subseteq\{0,1,\dots,n\}$ let $\chi_{ij}(x,y)=X_{ijxy}$ on the remaining $n-1$
elements. Each $\chi_{ij}$ is a \emph{tournament}: $\chi_{ij}(y,x)=1\xor\chi_{ij}(x,y)$. There are
$\binom{n+1}{2}=78$ such contractions for $n=12$. The three-term Grassmann--Plücker sign condition for
the rank-$4$ bracket function on a $4$-subset $\{a,b,c,d\}$ of the complement of $\{i,j\}$ is exactly
the rank-$2$ condition for $\chi_{ij}$ on that subset:

\begin{quote}
\textbf{(GP)} the three products $\bra{ijab}\bra{ijcd}$, $-\bra{ijac}\bra{ijbd}$, $\bra{ijad}\bra{ijbc}$
do not all have the same sign.
\end{quote}

This is the content of the Plücker relation
$\bra{ijab}\bra{ijcd}-\bra{ijac}\bra{ijbd}+\bra{ijad}\bra{ijbc}=0$: three non-zero reals summing to
zero cannot share a sign.

\begin{lemma}[Cut order]\label{lem:cutorder}
Let $\chi$ be a tournament on a finite set $X$ with $|X|\ge4$, let $r\in X$, and define for
$x,y\in X\setminus\{r\}$
\[
    d(x,y)\;=\;\chi(x,y)\xor\chi(r,x)\xor\chi(r,y).
\]
Then $\chi$ satisfies \textup{(GP)} on every $4$-subset of $X$ if and only if $d$ is a strict total
order on $X\setminus\{r\}$.
\end{lemma}

\begin{proof}
Reorient every $x\ne r$ by $t_x=1\xor\chi(r,x)$, leaving $r$ unchanged; that is, replace $\chi$ by
$\chi'(u,v)=\chi(u,v)\xor t_u\xor t_v$ with $t_r=0$. Then $\chi'(r,x)=1$ for all $x\ne r$ and
$\chi'(x,y)=d(x,y)$. Reorientation multiplies each of the three products in (GP) by the same sign, so
it preserves (GP).

Suppose (GP) holds. Apply it to a $4$-subset $\{r,x,y,z\}$: the sign bits of the three products are
$1\xor d(y,z)$, $d(x,z)$ and $1\xor d(x,y)$, and they are all equal exactly when
$d(x,y)=d(y,z)=1\xor d(x,z)$, which is precisely one of the two directed $3$-cycles on $\{x,y,z\}$.
Hence $d$ has no directed $3$-cycle. A tournament without directed $3$-cycles is transitive --- if
$x<y$ and $y<z$ but not $x<z$, then $x,y,z$ form one --- so $d$ is a strict total order.

Conversely, suppose $d$ is a strict total order. Choose reals $t_x$ strictly decreasing along it and
put $v_r=(0,1)$ and $v_x=(1,t_x)$ in $\RR^2$. Then $\dett(v_r,v_x)=-1<0$ and
$\dett(v_x,v_y)=t_y-t_x$, so the negativity bits of these $2\times2$ determinants are exactly
$\chi'$. Two-by-two determinants of vectors in the plane satisfy the Plücker identity, so (GP) holds
for $\chi'$ on every $4$-subset, hence for $\chi$.
\end{proof}

\begin{remark}[Why transitivity of the raw tournament would be wrong]\label{rem:counts}
It is tempting to impose transitivity on $\chi_{ij}$ itself. That is false: eleven vectors in a plane
have a \emph{circular} order, and three at $120^{\circ}$ form a directed $3$-cycle. Among the
$2^{\binom{m}{2}}$ tournaments on $m$ elements, exactly $(m-1)!\,2^{\,m-1}$ satisfy (GP) on all
$4$-subsets while only $m!$ are transitive; the ratio is $2^{\,m-1}/m$, which at $m=11$ is
$1024/11\approx93$. Imposing transitivity would delete realizations. Cutting the circle at one element
--- passing from $\chi$ to $d$ --- is what turns the circular order into a linear one, and
Lemma~\ref{lem:cutorder} says nothing is lost or gained by doing so.
\end{remark}

\subsection{The three layers}
Fix a neighbourly map $T$ on $n=12$ faces. The formula has one Boolean variable $X_S$ for each of the
$\binom{13}{4}=715$ brackets, together with the auxiliary variables introduced below.

\begin{description}[leftmargin=2.4em,style=nextline]
\item[Layer $S$ (definitions)] For each of the $66$ pairs $\{i,j\}\subseteq\{1,\dots,12\}$ and each
  pair $\{k,l\}$ of the ten remaining faces, a variable $o^{ij}_{kl}$ with the defining clauses of
  \[
     o^{ij}_{kl}\;=\;X_{0ijk}\xor X_{0ijl}\xor X_{ijkl}.
  \]
  By Theorem~\ref{thm:order} this is the order of $P_{ijk}$ and $P_{ijl}$ along $L_{ij}$; by
  Remark~\ref{rem:cut} it is the cut order of the contraction $\chi_{ij}$ with cut point $0$. Being a
  definition, this layer excludes no assignment of the bracket bits.
\item[Layer $H$ (transitivity on the $66$ affine lines)] For each such pair and each triple $k,l,m$ of
  the remaining faces, the two clauses expressing
  $o^{ij}_{kl}\wedge o^{ij}_{lm}\rightarrow o^{ij}_{km}$ and its converse orientation.
\item[Layer $A$ (transitivity on the $12$ lines at infinity)] For each face $b$ let $r_b$ be the
  smallest face other than $b$. For each pair $\{x,y\}$ of the ten faces other than $b,r_b$ a variable
  \[
      d^{b}_{xy}\;=\;X_{0bxy}\xor X_{0b r_b x}\xor X_{0b r_b y},
  \]
  and for each triple the two transitivity clauses.
\end{description}

The variable $o^{ij}_{kl}$ is introduced for $i<j$ and $k<l$ only. With the indices in another
order the symbol denotes a literal of that variable: reversing either pair complements it, and
reversing both leaves it unchanged, as the right-hand side of its definition requires. Likewise
$d^b_{xy}$ is introduced for $x<y$, and $d^b_{yx}$ denotes its complement.

Layer $A$ needs the separate treatment because for a pair $\{0,b\}$ the element $0$ is already one of
the two defining labels and cannot serve as the cut point; a different cut point $r_b$ is chosen.
Geometrically, $\bra{0,b,x,y}=-\dett(n_b,n_x,n_y)$ by Lemma~\ref{lem:cofactor}, so the contraction at
$\{0,b\}$ is the chirotope of the eleven other normals modulo $n_b$: eleven vectors in a plane, and
$d^b$ is their cut order.

\begin{theorem}[What $S$, $H$ and $A$ say]\label{thm:chirotope}
An assignment of the $715$ bits $X_S$ extends to a satisfying assignment of $S\wedge H\wedge A$ if and
only if the map $S\mapsto(-1)^{X_S}$, extended by alternation and set to zero on tuples with
repeated labels, is a uniform
chirotope of rank $4$ on the $13$ elements $\{0,1,\dots,12\}$. Moreover every realization in general
position gives such an assignment.
\end{theorem}

\begin{proof}
The auxiliary variables of $S$ and $A$ are defined by their layers, so an assignment of the $X_S$
extends in exactly one way; what $H$ and $A$ then require is that, for each of the $78$ contractions,
the cut order derived from $\chi_{ij}$ --- with cut point $0$ for the $66$ pairs of finite labels and
cut point $r_b$ for the $12$ pairs containing $0$ --- is a strict total order. By
Lemma~\ref{lem:cutorder} this holds for a given contraction if and only if that contraction satisfies
(GP) on all its $4$-subsets. Ranging over the contractions, $S\wedge H\wedge A$ is satisfiable over a
given bracket assignment if and only if all three-term Grassmann--Plücker sign conditions hold.
The alternating extension has every $4$-subset as a basis, so its support is the uniform matroid
$U_{4,13}$. This supplies the matroid-support hypothesis (B1$'$) of
\cite[Theorem 3.6.2, p.~138]{BLSWZ1999}; it must not be omitted for sign maps with zeros.
With $(x_1,x_2,x_3,x_4,y_1,y_2)=(a,b,i,j,c,d)$, condition (B2$''$) of that theorem excludes
the all-negative triple of products in (GP), and interchanging $a,b$ excludes the all-positive
triple. Conversely, (GP) implies this condition; repeated-label instances follow from alternation.
Thus the theorem identifies precisely these conditions with the rank-$4$ chirotope axioms,
proving the first claim.

For the second, let $q$ be a realization in general position. Its brackets are the $4\times4$ minors
of the $13\times4$ matrix of covectors, all non-zero by (G), so they form a uniform rank-$4$ chirotope
and satisfy every Plücker relation. Hence each contraction satisfies (GP), and
Lemma~\ref{lem:cutorder} gives a strict total order for every chosen cut point.
For the finite pairs this is the order of Theorem~\ref{thm:order}, satisfying $S$ and $H$;
for the pairs $\{0,b\}$ it is the cut order $d^b$, satisfying $A$.
This necessary direction uses only determinant identities and Lemma~\ref{lem:cutorder},
not the abstract chirotope characterization of \cite{BLSWZ1999}.
\end{proof}

\begin{remark}
The relational form of the same condition --- one clause of width six per Plücker relation and per
sign pattern --- would need $411\,840$ clauses for $n=12$. The formulation through $78$ cut orders
uses $46\,800$ clauses of width three and four (Appendix~\ref{app:numbers}).
This reduces the clause count; its effect on solving time requires measurement.
The broader use of SAT to study oriented-matroid realizability has precedents in
\cite{Schewe2010,Scheucher2023}. Those references motivate the SAT approach; the
cut-order encoding used here is established by the preceding lemmas.
\end{remark}

\section{The geometric layers \texorpdfstring{$B$ and $I$}{B and I}}\label{sec:geometric}

\subsection{Layer \texorpdfstring{$B$}{B}: face boundaries are simple}
For a face $f$ and two faces $a,b$ that are \emph{not} adjacent in $\link(f)$ --- equivalently, by
Lemma~\ref{lem:adjacency}, with $\{f,a,b\}\notin T$ --- the edges $E(f,a)$ and $E(f,b)$ are non-consecutive
edges of the boundary polygon of $F^f$, and their supporting lines meet at the single point $P_{fab}$.
Layer $B$ consists of the clauses
\[
    \neg\,\OnB(f,a;b)\;\vee\;\neg\,\OnB(f,b;a)
\]
for all such triples, where $\OnB$ is as in Definition~\ref{def:onb}, together with the defining
clauses of the $\OnB$ variables.

\begin{lemma}\label{lem:B}
Every realization in general position satisfies Layer $B$.
\end{lemma}

\begin{proof}
If both bits were $1$ then, by Lemma~\ref{lem:onb}, $P_{fab}$ would be interior to both $E(f,a)$ and
$E(f,b)$, so two non-consecutive closed edges of the boundary polygon of $F^f$ would meet, and the
polygon would not be simple, contradicting (R2).
\end{proof}

\subsection{Layer \texorpdfstring{$I$}{I}: orientation and reflex corners}
Layer $I$ has two parts. For each face $f$ it contains the defining clauses of the corner bits
$\refl(f;a,b)$ of Lemma~\ref{lem:sf} --- one auxiliary variable $s_f$ per face and, per corner, one
turn variable and the one helper variable that splitting its four-term exclusive-or introduces
(Appendix~\ref{app:numbers}) --- together with the \emph{orientation equation} of Lemma~\ref{lem:parity},
\[
   \refl(f;g,z_1)\;=\;\bigoplus_{v\notin\{f,g,z_0,z_1\}} \big(C_v\wedge B_v\big),
\]
where $g$ starts the chosen traversal of $\link(f)$ and $\{z_0,z_1\}=\Ends(f,g)$.
In release 1.0.0 each traversal starts at the smallest label in the link and proceeds
to the smaller of its two neighbours.
Either element of $\Ends(f,g)$ may play the role of $z_1$ --- Lemma~\ref{lem:parity} holds for
both, with $B_v$ read relative to the chosen one --- while the corner bit on the left, being attached
to the corner at $P_{f,g,z_1}$, is written with its pair normalized to link-cycle order as in
Lemma~\ref{lem:sf} and Remark~\ref{rem:order-matters}. The two choices give different clause sets, so
one is fixed once and for all, like the emission order, and belongs to the formula's identity; the
implementation takes $z_1$ to be the larger of the two labels. Layer $I$ contains further,
for each of the $44$ vertices $\{f,g,h\}\in T$, the three clauses
\[
   \neg\refl(f;g,h)\vee\neg\refl(g;f,h),\quad
   \neg\refl(f;g,h)\vee\neg\refl(h;f,g),\quad
   \neg\refl(g;f,h)\vee\neg\refl(h;f,g),
\]
each corner bit being written with its pair in link-cycle order as in Remark~\ref{rem:order-matters}.

\begin{lemma}\label{lem:I}
Every realization in general position satisfies Layer $I$, with $s_f$ given by
Lemma~\ref{lem:sf}.
\end{lemma}

\begin{proof}
With $s_f$ the traversal bit of Lemma~\ref{lem:sf}, the variable $\refl(f;a,b)$ takes the value ``the
corner of $F^f$ at $P_{fab}$ is reflex''. The orientation equation then holds by
Lemma~\ref{lem:parity}, and the three clauses at each vertex hold by Lemma~\ref{lem:onereflex}.
\end{proof}

\begin{remark}
The vertex clauses couple the corners of three different faces. They encode the local
intersection restriction of Lemma~\ref{lem:onereflex}; the other geometric clauses concern
one face polygon at a time.
\end{remark}

\section{The gauge}\label{sec:gauge}

Two operations on realizations preserve the underlying map and act on the bracket signs.

\begin{lemma}[The reorientation group]\label{lem:gaugegroup}
Let $G=\FF^{\,n+1}$ with coordinates $(\gamma,\epsilon_1,\dots,\epsilon_n)$ act on sign vectors by
\[
   X_S\;\longmapsto\;X_S\;\xor\;\Big(\gamma\;\xor\bigoplus_{i\in S,\ i\ge1}\epsilon_i\Big).
\]
Then $G$ maps the bracket vector of a realization to the bracket vector of a realization of the same
map, and the $\binom{n+1}{4}$ functionals $\varphi_S(\gamma,\epsilon)=\gamma\xor\bigoplus_{i\in S,
i\ge1}\epsilon_i$ span the dual of $G$.
\end{lemma}

\begin{proof}
Replacing $q_i$ by $-q_i$ leaves its plane unchanged and flips exactly the brackets
containing $i$: this is $\epsilon_i$. For $\gamma$, let $\tau(x)=Ax+b$ be an orientation-reversing
affine map of $\RR^3$ and $M=\left(\begin{smallmatrix}A&b\\0&1\end{smallmatrix}\right)$, so that a covector $q$
is carried to $qM^{-1}$. The image of a realization is a realization of the same map, since $\tau$ is
a homeomorphism of $\RR^3$ carrying planes to planes. All four rows transform by the same matrix, so
every bracket is multiplied by $\dett(M^{-1})=1/\dett A<0$ and every bit flips. Moreover the last row
of $M^{-1}$ is $(0,0,0,1)$, so $q_0M^{-1}=q_0$: the plane at infinity is fixed, as the action above
assumes.

For the span, suppose a vector $(\gamma,\epsilon)$ is annihilated by every $\varphi_S$, i.e.\
$\varphi_S(\gamma,\epsilon)=0$ for all $S$. Comparing $S=\{i,j,k,l\}$ with $i,j,k,l\ge1$ and
$S'=\{0,j,k,l\}$, which exists because $n\ge4$, gives $\epsilon_i=0$; as $i$ was arbitrary all
$\epsilon_i$ vanish, and then $\gamma=\varphi_S(\gamma,0)=0$. Hence the functionals span the dual.
\end{proof}

\begin{corollary}[Gauge]\label{cor:gauge}
There are brackets $S_k$, for $1\le k\le n+1$, whose functionals $\varphi_{S_k}$
form a basis of the dual of $G$. The action of $G$ on their sign patterns is
simply transitive. Thus every realization can be moved by a unique element of $G$
to one in which all these brackets are positive. Adding a unit clause
$\neg X_{S_k}$ for each $k=1,\dots,n+1$ therefore preserves the property that a realization yields a
satisfying assignment.
\end{corollary}

\begin{proof}
A spanning set contains a basis, which gives the $S_k$; a basis of the dual of a finite-dimensional
$\FF$-vector space makes the action of $G$ on the vector of values simply transitive. Given a
realization, apply the unique group element taking its pattern on $S_1,\dots,S_{n+1}$ to $0$; by
Lemma~\ref{lem:gaugegroup} the result is again a realization of the same map, now satisfying the unit
clauses.
\end{proof}

\begin{remark}
The gauge is a symmetry quotient, not a geometric restriction: it removes $2^{n+1}$-fold redundancy
from the search space. In the implementation the basis is chosen greedily among the brackets that
contain a designated \emph{gauge face} $\varphi$, completed by one bracket that does not contain it.
The functionals of the brackets through $\varphi$ have rank $n$. Indeed, put $\epsilon_0=0$.
For a vector in their common kernel, compare two such brackets whose other triples differ in
one label. This gives $\epsilon_i=\epsilon_0$ for every $i\ne\varphi$, by exchanging $i$ and
$0$ while fixing two other labels. The only remaining condition is $\gamma=\epsilon_\varphi$,
so the kernel has dimension one. Thus at most twelve of the thirteen pinned brackets
can contain $\varphi$. Which basis is chosen affects the shape of the search
but not the theorem. The gauge is recorded as part of the
formula's identity, because a formula with a different gauge is a different formula.
\end{remark}

\section{The formula and the reduction}\label{sec:formula}

\begin{definition}[The formula]\label{def:formula}
For a neighbourly map $T$ on $n=12$ faces and a gauge face $\varphi$, let $\Phi_T$ --- the gauge face
being fixed once and for all and suppressed from the notation --- be the CNF formula
in the variables
\[
  \underbrace{X_S}_{715}\;,\quad
  \underbrace{o^{ij}_{kl}}_{2\,970}\;,\quad
  \underbrace{d^{b}_{xy}}_{540}\;,\quad
  \underbrace{\OnB(i,j;u)}_{528}\;,\quad
  \underbrace{s_f,\ \text{turn and parity auxiliaries}}_{504}
\]
consisting of the layers $S$, $H$, $A$ (Section~\ref{sec:chirotope}), $B$ and $I$
(Section~\ref{sec:geometric}) emitted in that order, followed by the $13$ gauge clauses of
Corollary~\ref{cor:gauge}. Its size is
\[
\begin{array}{lrr}
\toprule
\text{layer} & \text{clauses} & \text{variables}\\
\midrule
\text{brackets} & 0 & 715\\
S & 23\,760 & 2\,970\\
H & 15\,840 & 0\\
A & 7\,200 & 540\\
B & 2\,640 & 528\\
I & 2\,724 & 504\\
\text{gauge} & 13 & 0\\
\midrule
\Phi_T & 52\,177 & 5\,257\\
\bottomrule
\end{array}
\]
\end{definition}

The emission order is part of the formula's identity: it fixes the numbering of the variables, and a
case or a cube in Section~\ref{sub:cases} names a region of the search space only relative to a fixed
numbering.

\begin{theorem}[Necessity]\label{thm:necessity}
Let $T$ be a neighbourly map on twelve faces and let $q$ be a realization of $T$. Then $\Phi_T$ is
satisfiable.
\end{theorem}

\begin{proof}
By Theorem~\ref{thm:genpos} we may assume $q$ satisfies (G), and by Corollary~\ref{cor:gauge} we may
assume in addition that the $13$ gauge brackets are positive, both replacements producing another
realization of the same $T$. Assign to $X_S$ the negativity bit of $\bra{S}$, to $o^{ij}_{kl}$ and
$d^b_{xy}$ the values forced by their defining clauses, to $\OnB(i,j;u)$ the value forced by
Definition~\ref{def:onb}, to $s_f$ the traversal bit of Lemma~\ref{lem:sf} and to each turn and parity
auxiliary the value forced by its definition. Layer $S$ and the definitional clauses of $A$, $B$ and
$I$ hold by construction; layers $H$ and $A$ hold by Theorem~\ref{thm:chirotope}; layer $B$ by
Lemma~\ref{lem:B}; layer $I$ by Lemma~\ref{lem:I}; the gauge clauses by the choice of representative.
\end{proof}

\begin{corollary}[Conditional non-existence]\label{cor:conditional}
Suppose that for each of the $59$ neighbourly maps $T$ of Theorem~\ref{thm:59} the formula $\Phi_T$ is
unsatisfiable. Then there is no neighbourly polyhedron with twelve faces satisfying
\textup{(H1)}--\textup{(H3)}; that is, the Question of Section~\ref{sec:intro} has a negative answer
within these conventions.
\end{corollary}

\begin{proof}
Such a polyhedron has trivalent vertices (Lemma~\ref{lem:trivalent}) and its induced map is
isomorphic to one of the $59$ representatives $T$ (Theorem~\ref{thm:59}). Relabel its faces by
that isomorphism, so that its induced map is exactly $T$. Lemma~\ref{lem:bridge} then gives a
realization of this representative, and Theorem~\ref{thm:necessity} makes $\Phi_T$ satisfiable,
contrary to hypothesis. Only the necessary direction of Theorem~\ref{thm:chirotope} is used;
this corollary therefore does not depend on the abstract characterization in \cite{BLSWZ1999}.
\end{proof}

\begin{remark}[No realizability conclusion]\label{rem:noconverse}
Satisfiability of some $\Phi_T$ would \emph{not} produce a polyhedron. Two gaps separate a model from
a realization: the layers are necessary conditions and are not claimed to be sufficient, and even a
complete uniform chirotope need not be realizable by real vectors --- non-realizable uniform oriented
matroids exist (see \cite[Sections~2--3]{Scheucher2023} for examples and discussion,
and \cite{BokowskiSturmfels1989} for general realizability methods).
This does not assert that any of our $59$ formulas has a non-realizable model.
A model would be a candidate to be examined, not a geometric counterexample.
\end{remark}

\subsection{Case decomposition and cube trees}\label{sub:cases}
Case decomposition permits parallel execution and bounded, resumable attempts.
It is optional for correctness; the unsplit formula corresponds to depth $d=0$.
We first state the decomposition into the $2^d$ cases of one fixed depth $d$, and then its
generalization to finite trees of cases, which is what the accompanying implementation records.

\begin{proposition}\label{prop:cases}
Let $p_1,\dots,p_d$ be distinct variables of $\Phi_T$ and, for $0\le c<2^{d}$, let $U_c$ be the
conjunction of the $d$ unit clauses assigning $p_m$ the $m$-th bit of $c$. If $\Phi_T\wedge U_c$ is
unsatisfiable for every $c$, then $\Phi_T$ is unsatisfiable.
\end{proposition}

\begin{proof}
A satisfying assignment of $\Phi_T$ satisfies $U_c$ for exactly one $c$, namely the one read off its
values at $p_1,\dots,p_d$.
\end{proof}

A fixed-depth partition can be refined locally: a case that exceeds the available time,
proof size or checker memory can be split again while the other cases are left unchanged.
Cube trees record precisely these successive refinements, so the implementation lets the
tree grow where it is needed. For the rest of this subsection $\Phi$ is any CNF formula in the variables
$1,\dots,V$, and an \emph{assignment} is a map $\alpha\colon\{1,\dots,V\}\to\{0,1\}$; it satisfies
the literal $x$ when $\alpha(x)=1$ and the literal $\neg x$ when $\alpha(x)=0$.

\begin{definition}[Cubes and splits]\label{def:cube}
A \emph{cube} is a set $C$ of literals in which no variable occurs twice; $\varnothing$ is the
\emph{empty cube}. An assignment satisfies $C$ when it satisfies every literal of $C$, and
$\Phi\wedge C$ denotes $\Phi$ together with one unit clause for each literal of $C$. A \emph{split}
of a cube $C$ is a sequence $W=(w_1,\dots,w_k)$, $k\ge1$, of distinct variables none of which
occurs in $C$. Its $2^k$ \emph{children} are the cubes $C\cup\{\ell_1,\dots,\ell_k\}$ with
$\ell_j\in\{w_j,\neg w_j\}$ for each $j$; each of them contains $C$ and has $|C|+k$ literals.
\end{definition}

\begin{lemma}[A split partitions its cube]\label{lem:split}
Let $W$ be a split of a cube $C$. Every assignment that satisfies $C$ satisfies exactly one child
of $C$ under $W$. Hence, if $\Phi\wedge C'$ is unsatisfiable for every child $C'$, then
$\Phi\wedge C$ is unsatisfiable.
\end{lemma}

\begin{proof}
Let $\alpha$ satisfy $C$. Then $\alpha$ satisfies the child $C\cup\{\ell_1,\dots,\ell_k\}$ if and
only if it satisfies each $\ell_j$, and for each $j$ it satisfies exactly one of $w_j$ and
$\neg w_j$. So it satisfies exactly one child: the one with $\ell_j=w_j$ when $\alpha(w_j)=1$ and
$\ell_j=\neg w_j$ when $\alpha(w_j)=0$. If $\alpha$ satisfied $\Phi\wedge C$, it would therefore
satisfy $\Phi\wedge C'$ for that child $C'$.
\end{proof}

\begin{definition}[Cube tree]\label{def:cubetree}
A \emph{cube tree} with root $C_0$ is a rooted tree whose nodes are labelled by cubes, such that
the root is labelled $C_0$ and each node that is not a leaf, say labelled $C$, carries a split $W$
of $C$ and has exactly $2^{|W|}$ children, one for each child of $C$ under $W$ and labelled by it. It
is \emph{refuted} for $\Phi$ when $\Phi\wedge L$ is unsatisfiable for the label $L$ of every leaf.
\end{definition}

A cube tree is finite. Along every path down from the root the labels gain at least one literal
at each step, and no cube has more than $V$ literals, so the height is at most $V-|C_0|$; and each
node has finitely many children.

\begin{theorem}[Coverage]\label{thm:coverage}
Let $\mathcal{T}$ be a cube tree with root $C_0$.
\begin{enumerate}[label=\textup{(\alph*)},leftmargin=2.4em]
\item Every assignment that satisfies $C_0$ satisfies the label of exactly one leaf of
  $\mathcal{T}$.
\item If $\mathcal{T}$ is refuted for $\Phi$, then $\Phi\wedge C_0$ is unsatisfiable. In
  particular, a cube tree with the empty root that is refuted for $\Phi$ shows that $\Phi$ is
  unsatisfiable.
\end{enumerate}
\end{theorem}

\begin{proof}
(a) By induction on the height of $\mathcal{T}$. If the root is a leaf, it is the only leaf and
the claim holds. Otherwise let $W$ be the split at the root, let $C_1,\dots,C_m$, $m=2^{|W|}$, be
the children of $C_0$ under $W$, and let $\mathcal{T}_t$ be the subtree below the child labelled
$C_t$. Each $\mathcal{T}_t$ is a cube tree with root $C_t$ and smaller height, and the leaves of
$\mathcal{T}$ are those of $\mathcal{T}_1,\dots,\mathcal{T}_m$. Let $\alpha$ satisfy $C_0$. By
Lemma~\ref{lem:split}, $\alpha$ satisfies exactly one $C_t$, and by induction it satisfies the
label of exactly one leaf of $\mathcal{T}_t$. For $s\ne t$ every label in $\mathcal{T}_s$ contains
$C_s$, because each label contains the label of its parent; as $\alpha$ does not satisfy $C_s$, it
satisfies no leaf label of $\mathcal{T}_s$.

(b) If an assignment satisfied $\Phi\wedge C_0$, then by (a) it would satisfy the label $L$ of
some leaf, hence $\Phi\wedge L$, which is unsatisfiable by hypothesis. For the empty root,
$\Phi\wedge\varnothing$ is $\Phi$.
\end{proof}

Part (a) says that the leaves of a cube tree divide the region of its root into disjoint regions,
with nothing left over; only part (b) is used below. Proposition~\ref{prop:cases} is the special
case of a tree with at most one split: for $d\ge1$ its cases $U_c$ are the children of the empty
cube under the split $(p_1,\dots,p_d)$, and for $d=0$ the tree consists of its root.

The implementation does not store a tree but everything that was done: possibly several
refutation attempts of one cube, and possibly several splits of one cube recorded by different
machines. The following lemma shows that this is harmless.

\begin{lemma}[Closed cubes]\label{lem:closure}
Let $\mathcal{R}$ be a set of cubes $C$ for which $\Phi\wedge C$ is unsatisfiable, and let
$\mathcal{S}$ be a set of pairs $(C,W)$ of a cube $C$ and a split $W$ of $C$. Define, by induction
on $V-|C|$, a cube $C$ to be \emph{closed} if $C\in\mathcal{R}$, or if there is
$(C,W)\in\mathcal{S}$ such that every child of $C$ under $W$ is closed; the children have more
literals than $C$, so this is already defined for them. Then every closed cube $C$ is the root of
a cube tree, refuted for $\Phi$, whose leaf labels lie in $\mathcal{R}$ and whose splits come from
$\mathcal{S}$. In particular $\Phi\wedge C$ is unsatisfiable for every closed cube $C$.
\end{lemma}

\begin{proof}
By the same induction. If $C\in\mathcal{R}$, the tree with the single node $C$ is refuted.
Otherwise choose $(C,W)\in\mathcal{S}$ whose children are all closed, take for each child a
refuted cube tree with that child as root, which exists by induction, and attach these trees below
a root labelled $C$ carrying the split $W$. The last claim is Theorem~\ref{thm:coverage}(b).
\end{proof}

In the implementation the role of $\mathcal{R}$ is played by the cubes with an admitted record of a
checked refutation, so the lemma applies to the extent that these records are true
(Remark~\ref{rem:attestation}), and that of $\mathcal{S}$ by the recorded splits
(Section~\ref{sec:protocol}). To make its result
reproducible it also selects one tree: at a closed cube it takes a refutation if there is one, and
otherwise the first split in a fixed order whose children are all closed. Every such choice is a
tree as in the proof, and which one is chosen does not affect the conclusion. A cube counts as
closed only through a refutation of that cube or a split of it. The certifier does not
infer closure of $C$ from closure of a proper subset $D\subset C$ of its literals,
although that inference would also be sound because $\Phi\wedge C$ implies $\Phi\wedge D$.

\begin{corollary}[Conditional non-existence from cube trees]\label{cor:treecover}
Suppose that for each of the $59$ neighbourly maps $T$ of Theorem~\ref{thm:59} there is a cube tree
with the empty root that is refuted for $\Phi_T$. Then there is no neighbourly polyhedron with
twelve faces satisfying \textup{(H1)--(H3)}.
\end{corollary}

\begin{proof}
By Theorem~\ref{thm:coverage}(b) each $\Phi_T$ is unsatisfiable, and Corollary~\ref{cor:conditional}
applies.
\end{proof}

\begin{remark}[A closed nonempty root settles only its region]\label{rem:pilotroot}
For a nonempty cube $C_0$, a refuted cube tree with root $C_0$ shows only that no satisfying
assignment of $\Phi$ satisfies $C_0$: a statement about one region of the search space. A
preliminary computation may, for instance, take as its root one case $U_c$ of a fixed
decomposition, written as a cube, and refute a tree below it. That settles one of the $2^d$
cases and says nothing about the others; in particular it does not prove the formula. The
implementation combines closed cubes into a refutation of $\Phi$ only as the leaves of a cube tree
with the empty root --- for example all $2^d$ cases of one decomposition --- and then by
Theorem~\ref{thm:coverage} for that tree. Corollary~\ref{cor:treecover} needs, for every one of
the $59$ formulas, a refuted tree whose root is the empty cube.
\end{remark}

The choice of splitting variables affects cost only, never correctness. The default
campaign first splits the empty cube of each formula on twelve order variables selected
by an adaptation of the proof-prefix heuristic of \cite{BattlemanReevesHeule2025}: bounded
solver runs count occurrences of variables in added clauses. This gives $2^{12}=4\,096$
initial cubes per formula. Subsequent splits use a bounded look-ahead heuristic, with four
variables per split by default, or fewer when the candidate pool or probe budget requires it. The initial depth
can be changed, including to zero; none of these policy choices is a hypothesis of the
reduction. Because Lemma~\ref{lem:split} and
Theorem~\ref{thm:coverage} hold for any choice, the heuristics need no correctness argument of
their own --- but the splits must be recorded, since coverage is a statement about one tree.

\section{The verification protocol}\label{sec:protocol}

A statement of the form ``for each of the $59$ formulas, every leaf of a cube tree with the empty
root is unsatisfiable'' is only as good as the evidence that each leaf was decided, and decided
about the right formula. We state the discipline the accompanying implementation enforces, since
it is part of what a reproduction has to repeat.

The package \texttt{neighbourly} builds the formulas.
\texttt{cubeproof} runs, records and certifies computations on fixed formulas;
\texttt{faces12-campaign} binds these operations to the $59$ maps and their pinned
formula hashes. A campaign fixes the formulas, requested roots and tool identities.
Workers can process disjoint shards, resume from their journals and transfer open
cubes through recorded handoffs. Ownership determines who works on a region;
only the admitted refutations and splits determine whether that region is closed.
An unfinished or undelivered region remains open.

Three proof modes implement the same acceptance rule. In \texttt{transient} mode
(the default), a proof is written, checked and deleted after its result is committed.
In \texttt{retain} mode, accepted proofs are kept for later checking.
In \texttt{stream} mode, a relay sends proof bytes directly to the checker and hashes
the byte stream; it does not keep a proof file. If a resource limit prevents a check
from completing, the leaf remains open and can be retried or subdivided. These
execution choices do not change $\Phi_T$ or the coverage theorem.

\begin{description}[leftmargin=1.6em,style=nextline]
\item[Two programs, one of them trusted] A CDCL solver (CaDiCaL) is used only as a \emph{proposer}:
  for a leaf cube $L$ it emits an LRAT refutation of $\Phi_T\wedge L$, which \texttt{cake\_lpr}
  \cite{TanHeuleMyreen2023} checks, either from a proof file written once and sealed or streamed
  through a pipe. The correctness of \texttt{cake\_lpr} is a machine-checked theorem carried down to
  machine code by the verified CakeML compiler. A leaf counts as refuted only when the checker's
  standard output is exactly the line \texttt{s VERIFIED UNSAT} followed by a newline,
  the process exits with code zero without a signal, and the CNF it
  read is the one regenerated from the formula and the cube. A leaf that unit propagation alone
  refutes gets a proof generated for it, which passes through the same checker. A solver's own
  claim of unsatisfiability is never accepted.
\item[Identity of the object] A formula is identified by the SHA-256 of its DIMACS text, and the
  bundle that carries it records the map, the layer string and the gauge face from which it was
  generated, so that it can be regenerated and compared byte for byte. A cube is written as its
  literals sorted by variable, so that its identity does not depend on the order in which it was
  reached. The CNF of a leaf is the DIMACS text of the formula, with the clause count in its header
  raised by the number of literals of the cube and one unit clause per literal of the cube appended
  in that order; every record names the hashes of the formula and of this CNF. Evidence about
  different formulas is never merged.
\item[Attestation] Each machine appends what it does to its own journal, a file of JSON records each
  of which carries its own hash and that of its predecessor: refutation attempts with their
  outcomes, splits, and satisfying assignments. A record of a refuted leaf is an
  \emph{attestation}: it states that the checker accepted a proof with a given hash for a CNF with
  a given hash. By default the proof itself is deleted after the check. The hashes detect
  accidental damage and reordering inside a journal; they do not authenticate its writer, and they
  do not detect the replacement of a whole journal or the removal of its last records. The final
  head of each journal that a result relies on must therefore be published independently of the
  file.
\item[Certification] A certifier, which runs neither solver nor checker, reads the journals,
  recomputes the hash of every leaf CNF that a record names from the formula and the cube, admits
  only refutations checked by a checker binary that the campaign names by its hash, and evaluates
  closure as in Lemma~\ref{lem:closure}. A formula counts as proved exactly when its empty cube is
  closed; a closed nonempty root is reported as such (Remark~\ref{rem:pilotroot}). A recorded
  satisfying assignment, which is checked against the clauses, is reported as an inconsistency
  if the empty cube of its formula is closed: by Lemma~\ref{lem:closure} and
  Theorem~\ref{thm:coverage} both cannot be true,
  so one of the attestations or the implementation is at fault. The certificate names the selected tree's refutations, the cubes
  that remain open and one hash over the selected leaves. A second certifier, written independently
  from the specification, must produce the same result from the same journals. Agreement of two
  certifiers checks the evaluation of closure and the selection, not the honesty of the journals.
\item[Independent verification] The default mode does not retain proofs; in the computation of
  Section~\ref{sec:status} the checked proofs amounted to about $110$ terabytes. An attested leaf is verified again in one of two ways. Where a proof was retained,
  the checker checks it again against the regenerated CNF, without the solver. Otherwise a second
  party recomputes the leaf: it regenerates the CNF and compares its hash with the record, runs the
  recorded solver again (or, for a leaf refuted by unit propagation, generates its proof again),
  has the checker verify the new proof, and compares the new proof's hash with the recorded one. Strict reproduction requires identical proof bytes under the recorded binary, options
  and execution profile; a difference fails that reproduction check. Determinism is tested
  on small workloads, not assumed as a mathematical theorem. A different checked proof
  still refutes the same leaf, but does not reproduce the recorded proof bytes. Either way
  the leaf is established anew, independently of the journal. Verifying a random sample of leaves
  tests the journals statistically and verifies only the leaves in the sample; verifying every
  selected leaf of every formula re-establishes all leaf refutations, subject to the remaining
  obligations in Section~\ref{sub:restson}. Neither a
  journal nor a proof is accepted without the corresponding check.
\item[Exact controls and a reference encoder] The identities of Section~\ref{sec:dictionary} are
  checked against exact rational arithmetic on explicit plane configurations: random ones in general
  position for Theorem~\ref{thm:order}, Lemma~\ref{lem:onb} and Lemma~\ref{lem:turn}, and, for Layers
  $B$ and $I$, which hold only for realizations, the tetrahedron and an exact rational realization of
  the Szilassi polyhedron \cite{GrunbaumSzilassi2009} perturbed into general position, for which the
  predicates have separately computed truth values. Two reference checks serve different purposes.
  The package reference encoder shares the production encoder's conventions and compares clauses,
  detecting transcription errors. The additional reference in \texttt{tests/reference} is written
  from this article with its own bracket numbering and sign calculations. It reads the emitted
  clauses and the names of their variables, recognizes the auxiliary definitions by their truth
  tables, and compares the resulting Boolean polynomials over $\FF$ with the predicates defined
  here. It also checks the substantive clauses, the gauge rank and reorientation invariance.
  This symbolic comparison covers all assignments of the bracket bits for each of the $59$
  fixed maps; separate rational tests check geometric interpretations on sampled arrangements
  and on the two known realizations, including relabellings and changes of gauge face.
  The reference reads the encoder's choices of link traversal and pinned corner and checks
  their admissibility; the pinned formula hashes fix the exact choices. Both references are
  maintained by this project. Neither constitutes external peer review or proves the geometric
  lemmas from agreement between programs.
\end{description}

The assurance argument has three distinct levels. The geometric reduction and the
completeness of the case list are mathematical obligations. Correct encoding, formula
identity and complete coverage are implementation obligations, supported here by exact
controls and separate computations; coverage itself is Theorem~\ref{thm:coverage}, and the
certifiers only evaluate its hypothesis on recorded evidence. Finally, the checker establishes
unsatisfiability of the concrete CNF it reads, subject to the execution assumptions of its
verification theorem; the small C layer through which the verified machine code reads its input
files, and, when a proof is streamed, the pipe through which it arrives, lie outside that theorem;
they are identified by the hashes recorded with each result. Formal verification of the checker does not discharge the
first two levels. The solver need not be trusted to assert unsatisfiability: its proposed
refutation is checked independently. \thmA{} nevertheless depends on the whole chain from
geometry to the checked formulas (Section~\ref{sub:restson}).

\begin{remark}[Attestation and verification are different guarantees]\label{rem:attestation}
The splits of a cube tree need no trust: whether a recorded split is a split in the sense of
Definition~\ref{def:cube} is decided by reading it, and its children are determined by it. Only the
leaves carry computational content. A certificate that a formula is proved establishes the
hypothesis of Theorem~\ref{thm:coverage}(b) for the selected tree at the level of attestation: each
leaf is covered by a record of an accepted check. It does not show that the writer of an admitted
record actually ran the checker on that CNF; a journal is not a proof. That a leaf is
unsatisfiable is established independently of the journals only by checking a retained proof
again or by recomputing the leaf. An independent verification of the whole computation therefore
verifies every selected leaf of every one of the $59$ formulas; a sample verifies only the leaves
it selects.
\end{remark}

\section{The computation and the proof of Theorem~A}\label{sec:status}

This section states the computational result, \propB{}, and derives \thmA{} from it
(Section~\ref{sub:result}); it then describes the computation that establishes \propB{}
(Sections~\ref{sub:campaign} and~\ref{sub:certificate}), the author's recomputation of a sample of
it (Section~\ref{sub:audit}), the checks of the encoder (Section~\ref{sub:checks}), and, in one
place, everything the result rests on and what has not yet been done
(Section~\ref{sub:restson}). The campaign definition, the journals, the certificate and the
audit are published as a dataset \cite{DataCampaign}, the software as \cite{Software};
Appendix~\ref{app:software} gives the identifiers and the route by which they can be checked,
and Appendix~\ref{sub:performula} the numbers formula by formula.

\Needspace{8\baselineskip}
\subsection{The result}\label{sub:result}

For each of the $59$ representatives $T$ of the classes of Theorem~\ref{thm:59} shipped with the
software (Section~\ref{sec:maps}), fix the formula $\Phi_T$ of Definition~\ref{def:formula}
built by the encoder of release 1.0.0 with gauge face $1$. Its SHA-256 hash identifies it:
Appendix~\ref{sub:performula} lists the prefixes, and the release pins the full hashes
(Appendix~\ref{app:software}).
Definition~\ref{def:formula} leaves some choices to the encoder --- the gauge face and gauge
basis, the traversal of each link and the pinned corners --- and fixes the formula only together
with them; the reference of Section~\ref{sec:protocol} checks the encoder's choices against the conditions this article states for them, and
Theorem~\ref{thm:necessity} holds for every choice that meets those conditions.

\begin{mainproposition}[computer-assisted]\hypertarget{propB}{}
All $59$ formulas $\Phi_T$ fixed above are unsatisfiable.
\end{mainproposition}

\propB{} is
established by a finite computation: for each $T$, a cube tree with the empty root
whose leaves were each refuted by an LRAT proof checked by \texttt{cake\_lpr}
(Section~\ref{sub:certificate}). It holds under the implementation and execution assumptions
listed in Section~\ref{sub:restson}.

\begin{proof}[Proof of \thmA{}]
A surface as in \thmA{} is a neighbourly
polyhedron with twelve faces
satisfying (H1)--(H3). Its twelve polygons are simple disks (H2) with distinct supporting planes
(H3), and any two of them intersect in a single common edge, that is, in a side of both
(H1). The cell structure that Definition~\ref{def:polyhedron} requires is automatic. The surface
is closed, so every side of a polygon is its intersection with another polygon, and with only
one, since three polygons through a common segment do not form a surface. A point in the relative
interior of a side therefore lies in no third polygon: it would lie on a second side of the same
polygon, and distinct sides of a simple polygon meet only at a common endpoint. Hence the
vertices are the endpoints of the sides and the edges are the sides, and closed disks and closed
segments form a regular cell decomposition. By the remark following Hypothesis~\ref{hyp:H}, the
polygons, having distinct supporting planes, are then maximal planar pieces of the surface, as
Definition~\ref{def:polyhedron} requires of faces.
By \propB{} the hypothesis of Corollary~\ref{cor:conditional} holds, and
Corollary~\ref{cor:conditional} gives the claim. Its proof follows such a polyhedron through
Theorem~\ref{thm:59}, Lemma~\ref{lem:bridge}, Theorem~\ref{thm:genpos},
Corollary~\ref{cor:gauge} and Theorem~\ref{thm:necessity} to a satisfying assignment of some $\Phi_T$.
\end{proof}

Large SAT-based proofs have been handled similarly before: the proof of the Boolean Pythagorean
triples problem, about $200$ terabytes, was validated but not distributed, and its published cube
files allow it to be regenerated \cite{HeuleKullmannMarek2016}; the proof of Schur number five,
about two petabytes, was certified with a formally verified checker \cite{Heule2018}.

\subsection{The campaign}\label{sub:campaign}
The computation was a single campaign, created with release 1.0.0 of the
accompanying software. The campaign fixes the $59$ formulas by the SHA-256 hashes of their DIMACS
texts, which are the hashes pinned in the release and reproduced by its encoder; it admits only
acceptances by one checker binary, named by its hash; and it fixes the policy described next. The
solver was CaDiCaL \cite{BiereEtAl2024},
\href{https://github.com/arminbiere/cadical/releases/tag/rel-3.0.1}{release 3.0.1}, run with the options
\texttt{-q -{}-lrat}; the checker was \texttt{cake\_lpr} \cite{TanHeuleMyreen2023}. The workers
ran the release image of the software: each journal records, at its start and at every
resumption, the hashes of the package, solver and checker of that image, though not the digest
of the image itself. The full identifiers are listed in Appendix~\ref{app:software}.

The empty cube of each formula was split on twelve variables chosen by the proof-prefix
heuristic of Section~\ref{sub:cases}, which gives $4\,096$ root cases per formula. An attempt on a
leaf gave the solver a wall-clock limit of $900$ seconds on a root case and $300$ seconds on a
deeper cube, and one gibibyte of memory; it capped the proof at four gibibytes and gave the
checker a wall-clock limit of the larger of $600$ seconds and $60$ seconds per started
$100$ megabytes of proof. An attempt that ran out of
time was not repeated: its cube was split and the children were attempted. There were
$76\,265$ such splits: $76\,260$ took four variables chosen by the bounded look-ahead heuristic
and one took three, because the look-ahead reached its time budget; the remaining four, made after the
look-ahead had failed or exhausted its budget, took four variables by a fixed fallback rule of
the implementation. As noted in Section~\ref{sub:cases}, these choices affect the cost only.

Each formula was assigned to one worker, which kept one journal. The $59$ workers ran from
19 November 2026, 17:14 UTC, to 28 November 2026, 22:53 UTC, on rented cloud machines, most of
them preemptible, and on one laptop; a worker that was interrupted or moved resumed from its
journal, and the journals record $92$ such restarts. An attempt interrupted in this way left no
record and was made again after the restart; no leaf has more than one recorded attempt. The
journals name the processor model of
every attempt: AMD EPYC 9655 ($27\,676$ CPU hours of solver and checker), EPYC 9V74
($3\,406$), EPYC 9754 ($1\,903$), EPYC 9R14 ($1\,182$) and AMD Ryzen 7 7840HS ($58$).

Before the campaign, a pilot with release 1.0.0rc1 had refuted the formulas of maps $1$ and $2$
from their empty roots, in a separate campaign, to estimate the cost \cite{DataPilot}. It left the
other $57$ formulas untouched, and nothing below uses it.

\subsection{The certificate and the proof of Proposition~B}\label{sub:certificate}
The two certifiers of Section~\ref{sec:protocol} read the $59$ journals and wrote byte-identical
certificates. Their verdict is that every formula is proved: for each of the $59$ formulas the
empty cube is closed. The selected cube trees have $1\,385\,631$ leaves and $76\,324$ splits, the
$59$ root splits and the $76\,265$ below them, and the largest leaf cube has $56$ literals. Of the
leaves, $1\,094\,080$ were refuted by proofs that CaDiCaL produced and $291\,551$ by unit
propagation, with a generated proof (Section~\ref{sec:protocol}); for each of these proofs the
journal records its acceptance by the admitted checker. The certificate reports no open cube, no
satisfying assignment, no inconsistency and no check by any other checker. It also names, for
each journal it reads, its number of records, its length in bytes and its final head, so that the
hash of the certificate file (Appendix~\ref{app:software}) fixes the journals, as
Section~\ref{sec:protocol} requires. The journals hold $1\,538\,548$ records, among them
$1\,461\,896$ attempts: the refutations and the $76\,265$ attempts that ran out of time,
$76\,241$ on solver time and $24$ on checker time. Solver and checker used $34\,225$ CPU hours
over all attempts, $24\,878$ of them on the refuted leaves; the longest refuted leaf took
$1\,201$ CPU seconds.

\begin{proof}[Proof of \propB{}]
The proof uses items (iii)--(vi) of Section~\ref{sub:restson} and the hash assumption stated
there. By Theorem~\ref{thm:coverage}(b) it suffices to have, for each representative $T$, a cube
tree with the empty root that is refuted for $\Phi_T$. By (iii), the formula that the campaign
pins for $T$ by its hash is $\Phi_T$. For each $T$ the certificate selects a cube tree with the
empty root from the recorded splits and refutations, as in Lemma~\ref{lem:closure}; by (v), its
splits are splits in the sense of Definition~\ref{def:cube}, and each of its leaves $L$ carries an
admitted record. Such a record attests that the \texttt{cake\_lpr} binary named by the campaign
accepted an LRAT refutation of the CNF whose hash the certifiers recompute from $\Phi_T$ and $L$,
that is, of the CNF of $\Phi_T\wedge L$. By (vi) that check took place, and by (iv), through the
verification theorem of \texttt{cake\_lpr} \cite{TanHeuleMyreen2023}, $\Phi_T\wedge L$ is then
unsatisfiable. Hence each of the $59$ trees is refuted.
\end{proof}

The computational step of this proof is the set of accepted checks of the leaves. Each was made
once, during the campaign, by the machine that recorded it, and its proof was then deleted; this
is why item (vi) is needed.

\subsection{Recomputation of a sample by the author}\label{sub:audit}
On 29 November 2026 the author recomputed $3\,450$ distinct leaves on a rented machine with an
AMD EPYC 7B12 processor, a processor type on which none of the leaves had been computed, with the
same release image: $50$ refuted leaves of the journal of each formula, and $500$ further leaves
drawn from all the leaves of the certificate, which the same software derived again from the
$59$ journals. Each sample consists of the leaves with the smallest values of a hash of a seed
and the leaf's identity, a pseudo-random choice determined by the seed; the seeds were chosen by
the author and are published with the data.

The audit used strict reproduction in the sense of Section~\ref{sec:protocol}. For each selected
leaf it regenerated the CNF from the formula and the cube and compared its hash with the record;
it produced a new proof, by running the recorded solver binary with the recorded options and no
time limit for the $2\,877$ leaves refuted by CaDiCaL, and by regenerating the proof for the
$573$ leaves refuted by unit propagation; it had \texttt{cake\_lpr} check the new proof; and it
compared the hash of the new proof with the hash in the journal. For all $3\,450$ leaves the new
proof was accepted and its hash equals the recorded one.

The refutations of these $3\,450$ leaves are thereby established anew, without relying on the
original records, although with the same software, the author's choice of seeds and the
author's machine. The audit checks reproducibility for the selected leaves and provides only
sample-based evidence about the campaign as a whole. It does not verify any unselected leaf
and cannot rule out even a single false record. Nor does it bear on the geometric reduction
or the encoder. An audit with a seed chosen by someone else would
be independent of the author's choices, and a complete recomputation, about $25\,000$ CPU hours
on the campaign's processors (Section~\ref{sub:campaign}), would independently re-establish all
leaf refutations.

\subsection{Machine checks of the reduction and the encoder}\label{sub:checks}
The geometric and encoding lemmas, the reduction and the coverage statements are proved here.
The case-list theorem uses the published classification, whose concrete representatives are
also recomputed and compared with the published data. The enumeration of Theorem~\ref{thm:59}
has been carried out and agrees in number with \cite{AltshulerBokowskiSchuchert1996} and class by
class with \cite{LutzManifoldPage}. The encoder produces the $59$ formulas, whose agreement with
Definition~\ref{def:formula} is checked as described in Section~\ref{sec:protocol}, and the
finite identities are tested by machine: Theorem~\ref{thm:order}, Lemma~\ref{lem:onb} and
Lemma~\ref{lem:turn} against exact arithmetic on random rational configurations,
Lemma~\ref{lem:cutorder} exhaustively on all tournaments with at most seven elements, which also
reproduces the counts of Appendix~\ref{app:numbers}, Lemma~\ref{lem:onereflex} through the
supplementary check of Remark~\ref{rem:octants}, and the gauge of Corollary~\ref{cor:gauge} by
running all $2^{13}$ group elements and observing that they give the thirteen pinned brackets
all $8\,192$ possible sign patterns within each orbit. The gauge therefore leaves
exactly one assignment in each orbit that satisfies the gauge clauses. The tests of
Lemmas~\ref{lem:onb} and~\ref{lem:turn} evaluate the encoder's own literals; the others check
the identities independently of it. As a positive control, the realizations with four and seven
faces satisfy every clause of the formulas that the same encoder builds for their maps, under
relabellings, changes of gauge face and perturbations into general position. None of these
checks replaces a proof given here.

\subsection{Verification and trust boundary}\label{sub:restson}
\thmA{} rests on items (i) and (ii) below, through Corollary~\ref{cor:conditional}, and on
\propB{}; \propB{} rests on items (iii)--(vi). For each item the table states what must hold, how
it is checked, and what lies outside those checks.

\begingroup\def\theHtable{trust}
\footnotesize
\renewcommand{\arraystretch}{1.15}
\begin{longtable}{@{}>{\raggedright\arraybackslash}p{0.14\textwidth}>{\raggedright\arraybackslash}p{0.265\textwidth}>{\raggedright\arraybackslash}p{0.29\textwidth}>{\raggedright\arraybackslash}p{0.235\textwidth}@{}}
\toprule
item & what must hold & how it is checked & outside the checks\\
\midrule
\endfirsthead
\multicolumn{4}{@{}l}{(continued)}\\
\toprule
item & what must hold & how it is checked & outside the checks\\
\midrule
\endhead
(i) reduction & the proofs of Sections~\ref{sec:polyhedra}--\ref{sec:formula}, with the cited
facts from topology and oriented matroids & written proofs in this paper & not formalized in a proof
assistant\\
(ii) case list & Theorem~\ref{thm:59}: the classification of
\cite{AltshulerBokowskiSchuchert1996}, itself computational & our exhaustive recomputation; a
program check of explicit bijections with \cite{LutzManifoldPage} & the classification and our
enumeration program\\
(iii) formulas & the encoder emits $\Phi_T$ of Definition~\ref{def:formula}; the campaign used
the pinned hashes & exact controls, the reference written from this article, positive controls
(Sections~\ref{sec:protocol}, \ref{sub:checks}); certifiers recompute every leaf CNF hash & the
encoder is tested, not formally verified\\
(iv) checker & an accepted LRAT refutation proves its CNF unsatisfiable & verification theorem of
\texttt{cake\_lpr} \cite{TanHeuleMyreen2023}; the binary is built from the verified assembly
\texttt{cake\_lpr.S} at a pinned commit (Appendix~\ref{app:software}) & its execution
assumptions, the C input layer, the assembler and linker, the operating system\\
(v) coverage & the certifiers evaluate closure and select the trees correctly & two separately
written certifiers sharing no code agree byte for byte & not formally verified; both written
within this project\\
(vi) attestations & each admitted record reports a check that took place on the CNF it names and
was executed correctly & journal heads fixed by the certificate (against later alteration, not false records); the
author's recomputation of
$3\,450$ leaves (Section~\ref{sub:audit}) & all other leaves, on the campaign's machines, among
them a consumer laptop\\
\bottomrule
\end{longtable}
\addtocounter{table}{-1}
\endgroup

Formulas, cubes, CNFs and proofs are identified by their SHA-256 hashes, so all of the above
also assumes that no two of the objects involved collide under SHA-256. The solver need not be
trusted. In the terms of Section~\ref{sec:protocol}, items (i) and (ii) are mathematical
obligations, items (iii) and (v) implementation obligations and item (iv) the checker; item (vi)
concerns the execution of the computation. A complete independent recomputation of the leaves
would replace reliance on the original executions in item (vi) by newly checked refutations,
subject to the assumptions of the new checking environment; it would leave items (i)--(v) as they are.

The following has not been done. Only the author's sample of leaves has been recomputed, not all
of them. The reduction has not been formalized in a proof assistant, and neither the encoder nor
the certifiers are formally verified. Recomputing any or all of the leaves needs only the
published software and data (Appendix~\ref{app:software}).

\subsection{Scope}\label{sub:scope}
\thmA{} and the reduction are stated for polyhedra satisfying (H1)--(H3). Dropping (H1) to allow
two faces to meet
in more than one edge, as in the eight-face examples of \cite{Mizhaev2026,RostVigh2026}, or in an
isolated additional point, dropping (H2) to allow faces with holes, or
allowing self-intersections, changes the object: vertices of degree exceeding three become possible,
the case list of Theorem~\ref{thm:59} no longer applies, and the $59$ formulas say nothing about those
variants. Statements made here for general $n$, such as Proposition~\ref{prop:euler} and
Lemma~\ref{lem:framing}, are proved; the computations, and the tests of the implementation on maps
with other numbers of faces, are finite checks of particular instances and establish nothing about
polyhedra with other numbers of faces. We also note again the difference from the dual problem: Schewe's theorem
\cite{Schewe2010} excludes polyhedral realizations of the $12$-vertex genus-$6$ triangulations, which
are combinatorially dual to our maps; realizability is not preserved by that duality, so it does not transfer
a non-realizability result from one problem to the other.

\appendix

\section{Numerical data}\label{app:numbers}

\subsection{The case list}
The enumeration of Theorem~\ref{thm:59} returns, for $n=12$ with the link of one face fixed,
$12\,144$ labelled orientable maps in $59$ isomorphism classes. Their automorphism orders are
\[
\begin{array}{lrrrrrr}
\toprule
|\Aut| & 1 & 2 & 3 & 4 & 6 & 12\\
\text{classes} & 39 & 9 & 1 & 7 & 2 & 1\\
\bottomrule
\end{array}
\qquad
\sum_{C}\frac{264}{|\Aut(C)|}=12\,144 .
\]
On the smaller sizes the same program returns one class for $n=4$ ($|\Aut|=24$), one for
$n=7$ ($|\Aut|=42$, the Császár torus) and none for $n=10$.

The automorphism orders are those stated in \cite{EllinghamStephens2005}, Theorem~4. The $59$
classes are those of the list of \cite{LutzManifoldPage} for genus $6$ and twelve vertices. The full correspondence, including all twelve-label bijections, is stored in
\texttt{data/fixtures/lutz\_correspondence.json}. The test applies them and compares
the normalized file hash with the published file; the source URL, retrieval date
and both raw and normalized hashes are recorded in \texttt{docs/SOURCES.md}.
Keeping the correspondence with the data avoids a second, manually maintained
numbering table in the article.

\subsection{Tournaments}
The counts behind Remark~\ref{rem:counts}, obtained by exhaustive enumeration of all tournaments
(the accompanying test suite recomputes them):
\[
\begin{array}{lrrrr}
\toprule
m & 4 & 5 & 6 & 7\\
\midrule
\text{tournaments satisfying (GP)} & 48 & 384 & 3\,840 & 46\,080\\
\text{transitive tournaments} & 24 & 120 & 720 & 5\,040\\
\bottomrule
\end{array}
\]
matching $(m-1)!\,2^{\,m-1}$ and $m!$ respectively.

\subsection{The formula}
Sizes are as in Definition~\ref{def:formula}; the distribution of clause widths, counted from the
emitted formula of the first map, is
\[
\begin{array}{lrrrrr}
\toprule
\text{width} & 1 & 2 & 3 & 4 & \text{total}\\
\midrule
S      &   &     & & 23\,760 & 23\,760\\
H      &   &     & 15\,840 & & 15\,840\\
A      &   &     & 2\,880 & 4\,320 & 7\,200\\
B      &   & 528 & 2\,112 & & 2\,640\\
I      &   & 324 & 1\,056 & 1\,344 & 2\,724\\
\text{gauge} & 13 & & & & 13\\
\midrule
\Phi_T & 13 & 852 & 21\,888 & 29\,424 & 52\,177\\
\bottomrule
\end{array}
\]
The pattern behind the table: a three-term exclusive-or definition contributes eight clauses of width
four, a two-term one contributes four clauses of width three, a conjunction contributes one clause of
width three and two of width two, transitivity contributes clauses of width three, and the boundary
clauses of $B$ and the vertex clauses of $I$ have width two. While a parity equation contains
more than four literals, we replace its first three literals by a fresh variable equal to their
exclusive-or. We encode the remaining equation directly. The original literals determine
all helper variables uniquely. For the first map of the shipped list the DIMACS text has
$5\,257$ variables and $52\,177$ clauses.

\subsection{The computation formula by formula}\label{sub:performula}
Map $k$ is the $k$-th map of the list shipped with the software, and its formula is identified
here by the first sixteen hexadecimal digits of its SHA-256 hash. For each formula the table gives
the leaves of the selected cube tree and, among them, those refuted by unit propagation; its
splits, including the root split; the largest number of literals in a leaf cube; the CPU time of
solver and checker over all attempts, in hours; and that of the longest refuted leaf, in seconds.
The first four numeric columns are read from the certificate, the last two from the journals.
The last row gives sums, computed before rounding, and in the columns max~$|C|$ and longest the
maxima. The CPU times mix the processor types of Section~\ref{sub:campaign} and are not a benchmark. The
formulas of maps $12$ and $26$ needed no split below the root: each of their $4\,096$ root cases
was refuted at the first attempt.

{\footnotesize
\renewcommand{\arraystretch}{0.88}
\begin{longtable}{@{}rlrrrrrr@{}}
\caption{The computation formula by formula.}\\
\toprule
$k$ & formula & leaves & unit & splits & max $|C|$ & CPU h & longest (s)\\
\midrule
\endfirsthead
\multicolumn{8}{@{}l}{\textsc{Table \thetable} (continued)}\\
\toprule
$k$ & formula & leaves & unit & splits & max $|C|$ & CPU h & longest (s)\\
\midrule
\endhead
1 & \texttt{f23cd5a8a2acea32} & 12\,766 & 2\,030 & 579 & 32 & 262.0 & 988\\
2 & \texttt{99bb3c0efbc90d99} & 15\,691 & 3\,699 & 774 & 44 & 303.4 & 1\,002\\
3 & \texttt{571180532868df53} & 21\,901 & 6\,478 & 1\,188 & 36 & 509.2 & 1\,000\\
4 & \texttt{49d23ce516a510dc} & 4\,786 & 46 & 47 & 20 & 151.7 & 989\\
5 & \texttt{32ac1f427c94fdc9} & 9\,016 & 232 & 329 & 20 & 432.2 & 997\\
6 & \texttt{784494b593f6e41f} & 21\,781 & 7\,426 & 1\,180 & 40 & 461.1 & 998\\
7 & \texttt{5f202385d4a3bea1} & 24\,961 & 2\,887 & 1\,392 & 44 & 554.8 & 999\\
8 & \texttt{d57f406f302f549a} & 32\,281 & 10\,754 & 1\,880 & 36 & 702.5 & 1\,021\\
9 & \texttt{fb31d98de74ee191} & 32\,371 & 3\,101 & 1\,886 & 32 & 1\,000.2 & 1\,004\\
10 & \texttt{b018badeaedd6f8c} & 6\,961 & 435 & 192 & 20 & 347.5 & 1\,013\\
11 & \texttt{d6ccda617b2cd3d6} & 5\,536 & 320 & 97 & 24 & 161.0 & 999\\
12 & \texttt{239081bcec33230b} & 4\,096 & 0 & 1 & 12 & 187.0 & 747\\
13 & \texttt{d9bb24cb842d8c62} & 15\,091 & 2\,110 & 734 & 36 & 313.5 & 994\\
14 & \texttt{ba5bf659538cbec2} & 4\,306 & 0 & 15 & 16 & 155.1 & 1\,004\\
15 & \texttt{d9a03fa20dc082d4} & 6\,601 & 597 & 168 & 28 & 191.1 & 1\,008\\
16 & \texttt{add116785d8f38d3} & 11\,551 & 1\,644 & 498 & 44 & 206.9 & 998\\
17 & \texttt{d62fd4947d48d592} & 36\,721 & 8\,384 & 2\,176 & 40 & 764.1 & 1\,015\\
18 & \texttt{6ad7580272d4a2c9} & 4\,726 & 100 & 43 & 20 & 128.2 & 1\,015\\
19 & \texttt{a92899cdbeef4f4b} & 13\,126 & 2\,045 & 603 & 24 & 434.6 & 1\,002\\
20 & \texttt{ae8792425ebf05e9} & 12\,871 & 3\,496 & 586 & 36 & 262.1 & 993\\
21 & \texttt{b79e796c5cdffdac} & 17\,506 & 1\,847 & 895 & 36 & 419.9 & 1\,001\\
22 & \texttt{30964552a8e8f616} & 8\,806 & 1\,679 & 315 & 20 & 364.5 & 990\\
23 & \texttt{7fb19252e807e02f} & 30\,196 & 5\,705 & 1\,741 & 32 & 793.5 & 1\,013\\
24 & \texttt{88ccecef9020f69e} & 45\,136 & 9\,269 & 2\,737 & 48 & 914.8 & 1\,010\\
25 & \texttt{71a4e2b2e3ed602d} & 54\,091 & 12\,584 & 3\,334 & 40 & 1\,148.7 & 1\,003\\
26 & \texttt{d9851021a7f91600} & 4\,096 & 0 & 1 & 12 & 106.9 & 810\\
27 & \texttt{a76104c4809de22e} & 8\,266 & 258 & 279 & 24 & 299.1 & 992\\
28 & \texttt{349cc51a2ce5245a} & 17\,461 & 3\,939 & 892 & 36 & 407.7 & 1\,201\\
29 & \texttt{a8214bb36f7dfe44} & 13\,486 & 3\,113 & 627 & 24 & 456.7 & 1\,006\\
30 & \texttt{39fed1af2e5acd47} & 22\,186 & 5\,166 & 1\,207 & 44 & 448.2 & 989\\
31 & \texttt{1a031acf1492125e} & 30\,803 & 5\,447 & 1\,782 & 36 & 856.0 & 1\,058\\
32 & \texttt{68a6f9e5e4c5c7a9} & 5\,806 & 26 & 115 & 24 & 236.1 & 999\\
33 & \texttt{eafb7f10e4d7490c} & 14\,506 & 1\,679 & 695 & 40 & 315.9 & 992\\
34 & \texttt{1ca5d8e29a6fae79} & 35\,941 & 12\,579 & 2\,124 & 40 & 738.7 & 985\\
35 & \texttt{2a2a6f952d75df7d} & 6\,661 & 149 & 172 & 24 & 221.0 & 992\\
36 & \texttt{15cc2f78e4937eca} & 19\,591 & 3\,552 & 1\,034 & 28 & 661.5 & 1\,019\\
37 & \texttt{153467944ad83bce} & 10\,636 & 553 & 437 & 24 & 414.5 & 1\,005\\
38 & \texttt{9ab5e964f61b1aa5} & 30\,571 & 5\,681 & 1\,766 & 36 & 850.0 & 1\,014\\
39 & \texttt{d4705bff5992144e} & 41\,011 & 13\,558 & 2\,462 & 44 & 858.6 & 997\\
40 & \texttt{c38f4639feeb9849} & 8\,686 & 840 & 307 & 28 & 245.5 & 990\\
41 & \texttt{432dd49e0c74749d} & 87\,316 & 27\,791 & 5\,549 & 56 & 1\,775.7 & 1\,003\\
42 & \texttt{0752fb6cf4f08c11} & 14\,521 & 2\,702 & 696 & 32 & 399.4 & 1\,013\\
43 & \texttt{2089b5ef1412eed7} & 47\,701 & 12\,747 & 2\,908 & 48 & 1\,019.7 & 998\\
44 & \texttt{0445ff6e12da0f8a} & 28\,111 & 2\,914 & 1\,602 & 24 & 980.5 & 1\,025\\
45 & \texttt{a54b9b340833fd20} & 25\,801 & 8\,323 & 1\,448 & 40 & 480.9 & 1\,001\\
46 & \texttt{efe9710c0827b138} & 56\,761 & 11\,287 & 3\,512 & 48 & 1\,166.2 & 991\\
47 & \texttt{09852c42acc27b89} & 26\,086 & 1\,544 & 1\,467 & 24 & 896.1 & 1\,017\\
48 & \texttt{81aaabd2f2dcd1ff} & 17\,011 & 1\,589 & 862 & 40 & 388.0 & 1\,002\\
49 & \texttt{ec87190cb76c99d5} & 30\,391 & 4\,495 & 1\,754 & 28 & 851.8 & 1\,024\\
50 & \texttt{75617f1095682db8} & 39\,436 & 7\,870 & 2\,357 & 40 & 840.4 & 979\\
51 & \texttt{a6eeec569539212f} & 17\,926 & 2\,103 & 923 & 32 & 524.1 & 1\,029\\
52 & \texttt{6a6ca9b3b1f5e243} & 31\,366 & 4\,519 & 1\,819 & 36 & 728.5 & 998\\
53 & \texttt{becb44f387941691} & 4\,756 & 26 & 45 & 20 & 287.0 & 1\,002\\
54 & \texttt{988de8866f06638d} & 30\,721 & 11\,637 & 1\,776 & 32 & 778.7 & 1\,033\\
55 & \texttt{69bbd78c83565d87} & 6\,676 & 771 & 173 & 28 & 130.3 & 998\\
56 & \texttt{e707fcfd6c2ee011} & 54\,901 & 18\,095 & 3\,388 & 36 & 1\,246.3 & 1\,002\\
57 & \texttt{23b9327340e0b7ab} & 20\,626 & 3\,167 & 1\,103 & 40 & 437.0 & 1\,003\\
58 & \texttt{fcb9a46a557ded6c} & 42\,736 & 11\,400 & 2\,577 & 36 & 1\,020.0 & 1\,003\\
59 & \texttt{83a90e2aa271ee40} & 80\,206 & 15\,163 & 5\,075 & 36 & 1\,988.6 & 1\,058\\
\midrule
 & all & 1\,385\,631 & 291\,551 & 76\,324 & 56 & 34\,225.4 & 1\,201\\
\bottomrule
\end{longtable}
}

\Needspace{10\baselineskip}
\section{The accompanying software}\label{app:software}

The software is published in the repository
\begin{center}
\url{https://github.com/pirozhkov-andrei/polyhedraproof}
\end{center}
and archived as \cite{Software}. The first version of this article, of 17 October 2026 and titled
\emph{Twelve pairwise adjacent faces: a chirotope reduction to Boolean unsatisfiability}, was
released with version 1.0.0rc1 of the software, and release 1.0.0 contains it unchanged. The
computation of Section~\ref{sec:status} was run with release 1.0.0, under the tag
\texttt{v1.0.0}; the source archive of that release holds the code, the data and the tests
referred to here, and its release image is the one listed below. The revision of 1 December 2026,
included in release 1.0.1, added \thmA{} and \propB{} and reported the computation.
It retained the section and statement numbers of the first version. Only the subsections of
Section~\ref{sec:status} and Appendix~\ref{sub:performula} were added or renumbered.
Section~\ref{sec:status} received a new title and Table~1 was added.
The present revision, dated 14 December 2026 and prepared for release 1.0.2, clarifies
the definitions, proofs and references. The code of release 1.0.1 is that of release 1.0.0
apart from version numbers. Strict recomputation requires the release image of 1.0.0
(Section~\ref{sub:audit}).

\subsection*{Identifiers and how to check the computation}
The data of the computation are published as \cite{DataCampaign}, with a description of each
file and the commands that check it. The identifiers needed are the campaign identifier and the
SHA-256 hashes of the certificate file, of the two programs and of the release image file:
\begin{center}
\footnotesize
\begin{tabular}{@{}ll@{}}
\toprule
campaign & \texttt{0f8b35ed0805b2df8100ea5745998f9e636fe1194a2299db2ee44472179dda2f}\\
certificate & \texttt{1e82e2ff89325645969fd9ca9c94ead9285bf0559310dec5c225e4be3513fa84}\\
\texttt{cake\_lpr} & \texttt{6526bd1462cfdaaa36662ebc87faa9dad7db330b6b3f9b8c175a7852a0e6eedd}\\
CaDiCaL 3.0.1 & \texttt{c3a77cbc3a354106b0cf0d710aae00d433a8250ba06805d5794b7b07991be7f4}\\
release image & \texttt{547a5556f7578fda63e210d61a4370b585fdf94eecb3565baf9a4c847dbe1dc4}\\
\bottomrule
\end{tabular}
\end{center}
The certificate file hash includes the final newline. The reports of the independent certifier
and of the audit of the $500$ leaves name the certificate in their field
\texttt{certificate\_sha256} by the hash of the same JSON document without that newline,
\begin{center}
\footnotesize\texttt{37aa4fdef62bfe8d593f05a8752ef2f393c5630a26983cddb3baac6d3d3a7d3c};
\end{center}
the report of each of the $59$ audits of one formula names in that field the certificate of
its own package of one journal.
The checker binary is built in the release image from the repository
\url{https://github.com/tanyongkiam/cake_lpr} at commit \texttt{a36874a8b750}, by assembling its
verified machine code \texttt{cake\_lpr.S} with its C input layer \texttt{basis\_ffi.c}; the
image keeps both sources, whose hashes the release pins, and the solver is built from CaDiCaL at
commit \texttt{c60730422e75}. The hashes of the $59$ formulas begin as listed in
Appendix~\ref{sub:performula}; the release
pins them in full, and its command \texttt{faces12-campaign formulas -{}-check} regenerates the
formulas and compares them. The route from this article to a check runs as follows; all steps run
on Linux x86-64 with Docker, except the independent certifier, which needs only Python 3.10 or later,
and the procedure may be stopped after any step.
\begin{enumerate}[label=(\arabic*),leftmargin=2.2em]
\item Verify the files of the dataset against its list of SHA-256 hashes.
\item Compare the SHA-256 of the release 1.0.0 image file \cite{Software} with the hash
  above, then load the image and run its self-check.
\item Recertify: build the evidence package of the $59$ journals with the release image, which runs
  the certifier and must reproduce the verdict and the certificate hash above (hours, at least
  $16$ gigabytes of memory); and run the independent certifier, one Python file of the source
  archive, which must write an identical certificate (about ten minutes, about $24$ gigabytes).
\item Recompute leaves of one formula with a seed of one's own: $50$ leaves of one formula took
  from $0.4$ to $3.9$ CPU hours on the processor of Section~\ref{sub:audit}, with about two
  gigabytes of memory.
\item Recompute a sample of any size, or all leaves, of the whole campaign: all leaves take about
  $25\,000$ CPU hours of the processors of Section~\ref{sub:campaign}.
\end{enumerate}

\subsection*{The implementation}
The implementation is written in Python, needs nothing beyond the standard
library at run time,
and runs CaDiCaL and \texttt{cake\_lpr} as external programs. Its code
refers to the statements of this paper by their \LaTeX{}
labels --- \texttt{lem:parity} for Lemma~\ref{lem:parity}, for instance --- which do not change when
the numbering does. The correspondence itself, statement by statement, with the code that implements
each one and the tests that check it, is the file \texttt{docs/THEORY\_MAP.md} of the repository. It
is generated from the article source in the repository and a register of claims kept with the code. A test
fails when it is out of date or names a statement, a function or a test that does not exist; so it
is kept there rather than copied here, where it could only go stale.

\section*{Use of generative artificial intelligence}
Generative AI tools assisted with reviewing mathematical arguments, developing and checking the
accompanying code, and drafting and revising the English exposition. These activities were part of
the development process; AI-generated suggestions and reviews are not evidence of mathematical
correctness, independent peer review, or formal verification. The author takes responsibility for
the mathematical claims, the software, and the final text. The verification protocol described in
Section~\ref{sec:protocol} uses the published source code and the LRAT checker, not AI judgements.
For the computation of Section~\ref{sec:status}, AI tools also assisted with the scripts that
deployed and monitored the workers on rented machines and with summarizing the journals. The
result does not depend on those scripts: a leaf counts only through a check by
\texttt{cake\_lpr} recorded in a journal; the certificate and the numbers reported in
Section~\ref{sec:status} can be recomputed from the published journals with the published
software and scripts, and the audit can be repeated with the published seeds.

\end{document}